\documentclass[a4paper,twoside,english,10pt]{amsart}
\usepackage{lmodern}
\usepackage[margin=1.3in]{geometry}
\usepackage{amssymb}
\usepackage{indentfirst}
\usepackage{enumitem}
\usepackage[nocompress]{cite}
\usepackage{hyperref}

\newtheorem{thm}{Theorem}[section]
\newtheorem{lem}[thm]{Lemma}
\newtheorem{prop}[thm]{Proposition}
\newtheorem{cor}[thm]{Corollary}
\newtheorem*{restatedthminner}{\restatedthmname}
\newcommand{\restatedthmname}{}
\newenvironment{restatedthm}[1]{\renewcommand{\restatedthmname}{Theorem \ref{#1}}\begin{restatedthminner}}{\end{restatedthminner}}
\theoremstyle{remark}
\newtheorem{rmk}[thm]{Remark}
\newtheorem{example}[thm]{Example}
\theoremstyle{definition}
\newtheorem{defin}[thm]{Definition}

\numberwithin{equation}{section}

\newcommand{\QQ}{\mathbb{Q}}
\newcommand{\cS}{\mathcal{S}}
\newcommand{\cH}{\mathcal{H}}
\newcommand{\Aff}{\mathrm{Aff}}
\newcommand{\Mon}{\mathrm{Mon}}
\newcommand{\Orb}{\operatorname{Orb}}
\newcommand{\lt}{\operatorname{lt}}
\newcommand{\lc}{\operatorname{lc}}
\newcommand{\N}{\operatorname{N}}
\newcommand{\rank}{\operatorname{rank}}

\title[Semigroups of polynomials via homotheties]{Semigroups of homotheties, monomials, and polynomials under composition}
\author{Wade Hindes}
\email{wmh33@txstate.edu}
\address{Department of Mathematics, Texas State University, San Marcos, TX 78666 USA}
\begin{document}
\begin{abstract}
We develop tools for studying the structure of semigroups generated by homotheties of a vector space, including simple criteria for such semigroups to be free and for them to decompose as free products. We then use these tools, via the leading term map and a natural action of monomials by homotheties, to study semigroups of polynomials under composition; for example, we show that polynomials whose leading coefficients are multiplicatively independent relative to their degrees generate a free semigroup. Finally, we apply these results to obtain asymptotics for the number of points of bounded height in semigroup orbits over number fields, and to show that for every $\kappa>0$ the orbit of a suitable point modulo a prime $\mathfrak{p}$ has more than $(\log\N\mathfrak{p})^{\kappa}$ elements for a set of primes of density one.
\end{abstract}
\maketitle
\section{Introduction}\label{sec:intro}
Until recently, arithmetic dynamics has been primarily concerned with the iterates of a single map $\phi\colon X\to X$ and with the arithmetic properties of the orbits $\{\phi^{n}(P)\,:\,n\geq1\}$. However, there has been increasing interest in the dynamics of semigroups of maps (and more generally of correspondences \cite{Ingram2019, Hyde2026}), where one considers instead the points obtained by evaluating arbitrary compositions of several maps; see, for instance, \cite{HinkkanenMartin1996,Kawaguchi2007,HealeyHindes2019,OstafeYoung2020,Mello2020,DoyleFiliTobin2021,Pakovich2022,MR4662644,BellHuangPengTucker2024,MR4988033,Beaumont2025}. To fix notation, let $X$ be a set and let $\phi_1,\dots,\phi_r\colon X\to X$. We write
\[\mathcal{S}=\langle\phi_1,\dots,\phi_r\rangle=\big\{\phi_{i_1}\circ\phi_{i_2}\circ\dots\circ\phi_{i_n}\,:\,n\geq1,\;1\leq i_1,\dots,i_n\leq r\big\}\]
for the semigroup generated by $\phi_1,\dots,\phi_r$ under composition, and for $P\in X$ we define the \emph{orbit} of $P$ under $\mathcal{S}$ to be the set
\[\Orb_{\mathcal{S}}(P):=\{f(P)\,:\,f\in\mathcal{S}\}.\]
When $r=1$, this is the usual forward orbit $\{\phi^{n}(P)\,:\,n\geq1\}$ of $P$ under $\phi=\phi_1$.

Several new difficulties arise immediately in this setting. First, the structure of the semigroup $\mathcal{S}$ can be much more complicated than that of the cyclic semigroup generated by a single map, and this structure clearly affects the structure of orbits. For instance, every relation $f=g$ between distinct words in the generators forces the corresponding orbit points $f(P)$ and $g(P)$ to agree for all $P$, so that the size of $\Orb_{\mathcal{S}}(P)$ depends on whether $\mathcal{S}$ is free, commutative, or something in between. Second, even if one understands the structure of $\mathcal{S}$, orbits can collapse: the evaluation map
\[\mathcal{S}\longrightarrow\Orb_{\mathcal{S}}(P),\qquad f\longmapsto f(P),\]
can fail to be injective, even when $\Orb_{\mathcal{S}}(P)$ is infinite. This behavior does not occur for a single map: if $\phi^{n}(P)=\phi^{m}(P)$ for some $n\neq m$, then $P$ is preperiodic and its orbit is finite. On the other hand, if $f(z)=z^2$ and $g(z)=(z-1)^2$, then $f(1/2)=g(1/2)=1/4$, even though $f\neq g$ and the orbit of $1/2$ under $\langle f,g\rangle$ is infinite, since it contains the points $f^{n}(1/2)=2^{-2^n}$. In particular, since many arithmetic questions about orbits, such as counting points in orbits of bounded height or estimating the size of orbits modulo primes, are first approached by counting elements of $\mathcal{S}$, both of these issues must be addressed.

In this paper, we develop tools to address these problems for semigroups of \emph{polynomials} in one variable. Our approach rests on two simple observations. First, the leading term map
\[\lt\colon\mathcal{S}\longrightarrow\lt(\mathcal{S}),\qquad f\longmapsto\lc(f)z^{\deg(f)},\]
is a semigroup homomorphism; see Section \ref{sec:polynomials}. Hence, we may use the composition of monomials to understand semigroups of polynomials. In particular, when the leading term map is injective, the structure of $\mathcal{S}$ is determined by that of the semigroup of monomials $\lt(\mathcal{S})$. Moreover, since a polynomial behaves like its leading term at points of large absolute value, injectivity of the leading term map is also the key to ruling out the collapse of orbits discussed above; see Theorem \ref{thm:strongly-wandering}. Second, monomials act naturally on a vector space via affine linear transformations: if $\Gamma$ denotes the abelian group generated by the leading coefficients of the elements of a semigroup of monomials under multiplication, then $cz^d$ acts on the $\QQ$-vector space $\Gamma\otimes_{\mathbb{Z}}\QQ$ by the homothety $u\mapsto du+(c\otimes1)$; see Lemma \ref{lem:monomial+action}. This turns questions about compositions of polynomials into questions about semigroups of affine maps, where tools from linear algebra become available. Moreover, semigroups of affine maps are interesting in their own right; see, for instance, \cite{Klarner1982,BergelsonMisiurewiczSenti2006,CalegariKochWalker2017,KolpakovTalambutsa2022,AounMallahiKarai2026}. With this in mind, we develop some general strategies for studying the structure theory of semigroups of homotheties in Section \ref{sec:homotheties}.
\\[5pt]
\noindent\textbf{Notation.} Throughout, all semigroups of maps are semigroups under composition. A semigroup generated by $r$ elements is \emph{free of rank $r$} if distinct nonempty words in the generators give distinct elements. For $m\geq1$, we let $\mathcal{A}(m)$ denote the free commutative semigroup of rank $m$, which we identify with the set $\mathbb{Z}_{\geq0}^m\setminus\{0\}$ and the operation of addition.\\[5pt] 
\noindent\textbf{Semigroups of homotheties.} Let $F$ be a field and let $V$ be a vector space over $F$. Recall that a \emph{homothety} of $V$ is a map of the form $A(u)=P+\rho(u-P)$ for some $P\in V$ and some $\rho\in F^\times\setminus\{1\}$; we call $\rho=\rho(A)$ the \emph{ratio} of $A$ and $P=P(A)$, its unique fixed point, the \emph{center} of $A$. Moreover, points $P_1,\dots,P_r\in V$ are \emph{affinely independent} if $P_2-P_1,\dots,P_r-P_1$ are linearly independent. 

Our first main result gives simple conditions on the ratios of homotheties with affinely independent centers which ensure that they generate a free semigroup.
\newcommand{\ThmFreeHomothetiesBody}{ Let $r\geq2$ and let $A_1,\dots, A_r$ be homotheties of $V$ with ratios $\rho_1,
\dots, \rho_r$ and affinely independent centers $P_1,\dots, P_r\in V$. Then the semigroup $\mathcal{S}=\langle A_1,\dots, A_r\rangle$ is free of rank $r$ in each of the following cases:
\begin{enumerate}
    \item[\textup{(1)}] $F$ is an ordered field, $\rho_i>0$ for all $1\leq i\leq r$, and $\rho_i^{-1}+\rho_j^{-1}\leq 1$ for all $i\neq j$.  
    \vspace{.1cm} 
    \item[\textup{(2)}] $F$ has a non-archimedean absolute value $|\cdot|$ such that either $|\rho_i|<1$ for all $1\leq i\leq r$ or $|\rho_i|>1$ for all $1\leq i\leq r$.     
\end{enumerate}
}
\begin{thm}\label{thm:free+homotheties}\ThmFreeHomothetiesBody\end{thm}
The proof of Theorem \ref{thm:free+homotheties} proceeds by first using barycentric coordinates to replace a semigroup of homotheties with an isomorphic \emph{standard model} that depends only on the ratios of the generators (see Theorem \ref{thm:model}) and then applying a ping-pong argument to the standard model. We note that when the centers $P_1,\dots,P_r$ are linearly independent, part (1) of Theorem \ref{thm:free+homotheties} follows from a slight modification of the coordinatewise ping-pong argument in \cite{Hindes2026FreeSemigroups}. However, the standard model is what allows us to handle centers that are only affinely independent, which is essential for our applications to monomials and polynomials; see Remark \ref{rmk:intro+lt+free} below.

As a consequence of Theorem \ref{thm:free+homotheties}, we obtain a simple criterion for freeness of semigroups of polynomials in terms of their leading coefficients and degrees. Let $K$ be a field, and let $c_1,\dots,c_r\in K^\times$ and $d_1,\dots,d_r\geq2$. We say that $c_1,\dots,c_r$ are \emph{multiplicatively independent relative to $d_1,\dots,d_r$} if the only $t_1,\dots,t_r\in\mathbb{Z}$ satisfying
\[c_1^{t_1}\cdots c_r^{t_r}=1\qquad\text{and}\qquad t_1(d_1-1)+\dots+t_r(d_r-1)=0\]
are $t_1=\dots=t_r=0$; see Definition \ref{def:rel+indep} and Proposition \ref{prop:centers+indep} for equivalent formulations. For instance, this holds whenever $c_1,\dots,c_r$ are multiplicatively independent in the usual sense.
\begin{thm}\label{thm:intro+lt+free}
Let $K$ be a field, and let $f_1,\dots,f_r\in K[z]$ be polynomials of degrees $d_i=\deg(f_i)\geq2$ with leading coefficients $c_i=\lc(f_i)$. If $c_1,\dots,c_r$ are multiplicatively independent relative to $d_1,\dots,d_r$, then $\langle f_1,\dots,f_r\rangle$ is a free semigroup of rank $r$.
\end{thm}
\begin{rmk}\label{rmk:intro+lt+free} Theorem \ref{thm:intro+lt+free} improves \cite[Corollary 6]{Hindes2026FreeSemigroups}, which requires the leading coefficients $c_1,\dots,c_r$ to be multiplicatively independent. For example, if $K=\QQ$, then $\langle 2z^2+1,\,4z^2+z\rangle$ is a free semigroup of rank $2$ by Theorem \ref{thm:intro+lt+free}, even though its leading coefficients $2$ and $4=2^2$ are multiplicatively dependent. 
\end{rmk}

We also prove new results for producing free products of semigroups, where the factors need not be cyclic. Recall that if $\mathcal{S}$ is generated by subsemigroups $\mathcal{S}_1,\dots,\mathcal{S}_n$, then $\mathcal{S}=\mathcal{S}_1*\dots*\mathcal{S}_n$ is the free product of the $\mathcal{S}_i$ if every element of $\mathcal{S}$ can be written uniquely as $s_1\circ\dots\circ s_k$ with $s_t\in\mathcal{S}_{i_t}$ and $i_t\neq i_{t+1}$ for $1\leq t<k$. These results are achieved via a generalization of the usual ping-pong lemma (see Lemma \ref{lem:pingpong}) combined with non-archimedean arguments. 
\newcommand{\ThmFreeProductsBody}{ Let $\mathcal{S}$ be a semigroup of homotheties of a vector space $V$. Moreover, assume that there are subsemigroups $\mathcal{S}_1,\dots,\mathcal{S}_n\subseteq\mathcal{S}$ and some nonempty finite set of non-archimedean places $\Sigma$ on $F$ such that the following conditions hold:
\begin{enumerate}
    \item[\textup{(1)}] $\mathcal{S}=\langle \mathcal{S}_1\cup\dots\cup \mathcal{S}_n\rangle$.
    \vspace{.15cm}
    \item[\textup{(2)}] There are affinely independent $P_1,\dots,P_n\in V$ such that $P(s)=P_i$ for all $s\in\mathcal{S}_i$.
    \vspace{.15cm}
    \item[\textup{(3)}] $|\rho(s)|_v<1$ for all $v\in\Sigma$ and all $s\in\mathcal{S}$.
    \vspace{.15cm}
    \item[\textup{(4)}] For each $1\leq i\leq n$, the map $\mathcal{S}_i\rightarrow\mathbb{R}^{|\Sigma|}$ given by $s\mapsto\big(|\rho(s)|_v\big)_{v\in\Sigma}$ is injective.
    \vspace{.1cm}
\end{enumerate}
Then $\mathcal{S}=\mathcal{S}_1*\dots*\mathcal{S}_n$ is a free product. Moreover, the same conclusion holds if \textup{(3)} is replaced with $|\rho(s)|_v>1$ for all $v\in\Sigma$ and all $s\in\mathcal{S}$.
}
\begin{thm}\label{thm:free+products+subsemigroups}\ThmFreeProductsBody\end{thm}
In particular, since semigroups of monomials act on vector spaces via homotheties, we obtain the following result: arbitrary free products of free commutative semigroups can be realized by composing monomials; compare to \cite[Proposition 6.8]{Hindes2026PartiallyCommutative}.
\newcommand{\ThmFreeProductMonomialsBody}{ Let $K$ be a field of characteristic zero and let $r,m_1,\dots,m_r\geq1$. Then there exist monomials $f_{ij}\in K[z]$, for $1\leq i\leq r$ and $1\leq j\leq m_i$, such that
\[\big\langle f_{ij}\,:\,1\leq i\leq r,\;1\leq j\leq m_i\big\rangle\cong\mathcal{A}(m_1)*\dots*\mathcal{A}(m_r).\]
}
\begin{thm}\label{thm:partially+commutative+monomials}\ThmFreeProductMonomialsBody\end{thm}
\begin{rmk}\label{rmk:intro+monomial+example}
For example, if $K=\QQ$, then the proof of Theorem \ref{thm:partially+commutative+monomials} shows that
\[\big\langle 2^{59}z^{60},\;2^{89}z^{90},\;3^{59}z^{60},\;3^{89}z^{90},\;3^{149}z^{150}\big\rangle\cong\mathcal{A}(2)*\mathcal{A}(3),\]
where the factors are $\langle 2^{59}z^{60},\,2^{89}z^{90}\rangle\cong\mathcal{A}(2)$ and $\langle 3^{59}z^{60},\,3^{89}z^{90},\,3^{149}z^{150}\rangle\cong\mathcal{A}(3)$. 
\end{rmk}
\begin{rmk}\label{rmk:intro+comparison}
The conclusion of Theorem \ref{thm:partially+commutative+monomials} is the same as that of \cite[Proposition 6.8]{Hindes2026PartiallyCommutative}. However, the method of proof is very different. Here we use a ping-pong argument for the action of monomials on a vector space by homotheties, whereas in \cite{Hindes2026PartiallyCommutative} we used a ping-pong argument for the natural action of polynomials on $K[z]$ together with Mason's $abc$-theorem \cite{Mason1984}. Moreover, combining the ideas here with the leading term map above, we can produce many new free products of commutative semigroups of polynomials which are not monomials; see Theorem \ref{thm:lt+free+product} and Example \ref{ex:conjugate+powers} below.   
\end{rmk}

Finally, with these new tools for determining the structure of semigroups of polynomials in place, we now apply them to the study of orbits. In what follows, $K$ is a number field with ring of integers $\mathfrak{o}_K$ and unit group $\mathfrak{o}_K^{\times}$, and $h\colon K\to\mathbb{R}_{\geq0}$ denotes the absolute logarithmic Weil height. Moreover, we say that $c_1,\dots,c_r\in K^\times$ are \emph{multiplicatively independent modulo units} if $c_1^{t_1}\cdots c_r^{t_r}\in\mathfrak{o}_K^{\times}$ for some $t_1,\dots,t_r\in\mathbb{Z}$ only when $t_1=\dots=t_r=0$. Then we have the following result; compare to \cite[Theorem 1.6]{MR4988033} and \cite[Corollary 9]{MR4662644}.
\begin{thm}\label{thm:intro+orbits}
Let $r\geq2$, and let $f_1,\dots,f_r\in K[z]$ be polynomials of degrees $d_i\geq2$ whose leading coefficients $c_1,\dots,c_r$ are multiplicatively independent modulo units. Then $\mathcal{S}=\langle f_1,\dots,f_r\rangle$ is free of rank $r$, and for every $\mathcal{S}$-escape point $P\in K$ \textup{(}see Definition \ref{def:escape+point}\textup{)}, the following statements hold:
\vspace{.1cm}
\begin{enumerate}
    \item[\textup{(1)}] The evaluation map $\mathcal{S}\to K$ given by $f\mapsto f(P)$ is injective.
    \vspace{.15cm}
    \item[\textup{(2)}] If $d_1,\dots,d_r$ are not all powers of a single integer, then there is a constant $c(P)>0$ such that
    \[\#\{Q\in\Orb_{\mathcal{S}}(P)\,:\,h(Q)\leq x\}\sim c(P)\,x^{\alpha},\vspace{.1cm}\]
    where $\alpha>0$ is the unique solution to $d_1^{-\alpha}+\dots+d_r^{-\alpha}=1$.
    \vspace{.15cm}
    \item[\textup{(3)}] For every $\kappa>0$, the orbit of $P$ modulo $\mathfrak{p}$ contains more than $(\log\N\mathfrak{p})^{\kappa}$ points for a set of primes $\mathfrak{p}$ of $K$ of logarithmic analytic density one; see Definition \ref{def:log+density}.
\end{enumerate}
\vspace{.1cm}
Moreover, for all such $\mathcal{S}$, there are infinitely many $\mathcal{S}$-escape points $P\in K$.
\end{thm}
\begin{rmk}
The hypothesis in Theorem \ref{thm:intro+orbits} is equivalent to the two conditions $\Gamma(\mathcal{S})\cap\mathfrak{o}_K^\times=\{1\}$ and $\rank\Gamma(\mathcal{S})=r$, where $\Gamma(\mathcal{S})$ is the subgroup of $K^\times$ generated by $c_1,\dots,c_r$ under multiplication. More general and more precise versions of statements (1), (2), and (3) are given in Theorem \ref{thm:strongly-wandering}, Theorem \ref{thm:ht+count+poly}, and Theorem \ref{thm:orbits+mod+p} and Corollary \ref{cor:orbits+mod+p}, respectively.
\end{rmk}

\smallskip
\noindent\textbf{Acknowledgments.} We thank the American Institute of Mathematics for hosting the workshop, the Dynamics of Multiple Maps, in November 2025, which inspired some of the ideas in this paper. Moreover, we used the AI assistant Claude to search the literature on semigroups of affine maps, to help develop the details of several of the arguments in Section \ref{sec:homotheties} (most importantly, the argument replacing the linear independence of translational parts used by the author in \cite{Hindes2026FreeSemigroups} with the affine independence of centers), and to help prepare the typesetting of this paper.
\section{Ping-pong lemmas}\label{sec:pingpong}
We begin with some notation. Given semigroups $\cS_1,\dots,\cS_n$, a \emph{reduced word} for $\cS_1,\dots,\cS_n$ is a nonempty finite sequence $(s_1,\dots,s_k)$ with $s_t\in\cS_{i_t}$ for all $t$ and $i_t\ne i_{t+1}$ for $1\leq t<k$; that is, consecutive letters lie in different factors. The free product $\cS_1*\dots*\cS_n$ is the set of reduced words for $\cS_1,\dots,\cS_n$. The product is concatenation, followed by merging the two adjacent letters if they lie in the same factor. If the $\cS_i$ are subsemigroups of a semigroup $\cS$ that generate it, the canonical map $\pi\colon\cS_1*\dots*\cS_n\to\cS$ multiplies out the word. We write $\cS=\cS_1*\dots*\cS_n$ when $\pi$ is an isomorphism. In particular, we have the following test for determining when a semigroup is a free product of subsemigroups, which is a version for semigroups of the classical ping-pong lemma; see, for instance, \cite{Tits1972,delaHarpe2000}. This version first appeared in \cite[Lemma 6.3]{Hindes2026PartiallyCommutative}, and we include its short proof for the convenience of the reader.  
 
\begin{lem}[Ping-pong]\label{lem:pingpong}
Let $\cS=\langle\cS_1\cup\dots\cup\cS_n\rangle$ act on the left on a set $X$, with $n\ge2$. Suppose there are pairwise disjoint subsets $X_1,\dots,X_n\subseteq X$ and a point $x_0\in X\setminus\bigcup_iX_i$ such that, with $Y_i:=\{x_0\}\cup\bigcup_{j\ne i}X_j$, for all $i$:
\begin{enumerate}[label=\textup{(\arabic*)}]
\item $\cS_i\cdot Y_i\subseteq X_i$;
\item the map $\cS_i\times Y_i\to X$, $(s,y)\mapsto s\cdot y$, is injective.
\end{enumerate}
Then $\cS=\cS_1*\dots*\cS_n$.
\end{lem}
 
\begin{proof}
The map $\pi$ is surjective by definition. For a reduced word $w=(s_1,\dots,s_k)$ with $s_t\in\cS_{i_t}$, put $p(w)=s_1\cdot(s_2\cdot(\cdots(s_k\cdot x_0)))$, and put $p(\varnothing)=x_0$ for the empty word. Induction on $k$ using (1) shows that $p(w)\in X_{i_1}$ when $k\ge1$. Indeed, $p(s_2,\dots,s_k)$ is either $x_0$ or lies in $X_{i_2}$ with $i_2\ne i_1$, so it lies in $Y_{i_1}$.
 
Next, we show by induction on $k+k'$ that $p(w)=p(w')$ implies $w=w'$. In particular, since $p(w)=\pi(w)\cdot x_0$, this gives injectivity of $\pi$. If exactly one word $w$ or $w'$ is empty, one side is $x_0$ and the other lies in some $X_j$, a contradiction. If both are nonempty, then $p(w)\in X_{i_1}\cap X_{i'_1}$ forces $i_1=i'_1$. Condition (2), applied to $s_1\cdot p(s_2,\dots)=s'_1\cdot p(s'_2,\dots)$ with both points in $Y_{i_1}$, gives $s_1=s'_1$ and $p(s_2,\dots)=p(s'_2,\dots)$. By induction the shortened words agree.
\end{proof}
 
For freeness of semigroups generated by injective maps, the following simpler variant is often convenient. In what follows we say that a semigroup $\cS=\langle g_1,\dots,g_r\rangle $ is \emph{free of rank $r$} if $\langle g_1\rangle*\dots*\langle g_r\rangle\to\cS$ is an isomorphism and each $\langle g_i\rangle$ is infinite cyclic. Equivalently, distinct nonempty words in the $g_i$ give distinct elements.
 
\begin{lem}\label{lem:pingpong-free}
Let $X$ be a nonempty set, and let $g_1,\dots,g_r\colon X\to X$ be injective. Suppose there are pairwise disjoint subsets $X_1,\dots,X_r\subseteq X$ with $g_i(X)\subseteq X_i$, and that no nonempty word in the $g_i$ equals $\mathrm{id}_X$. Then $g_1,\dots,g_r$ generate a free semigroup of rank $r$.
\end{lem}
 
\begin{proof}
Suppose $g_w=g_{w'}$ for distinct nonempty words $w$ and $w'$. Cancel the longest common prefix, using injectivity. If one remaining word is empty, the other gives a nonempty word equal to $\mathrm{id}_X$, which is excluded. Otherwise $g_ig_v=g_jg_{v'}$ with $i\ne j$. Evaluating at any point gives a common element of $X_i$ and $X_j$, which is a contradiction.
\end{proof}
 Finally, when the elements of a semigroup sit inside a larger group (and so have inverses), we make use of the following result, which relates the free product of a collection of subsemigroups to the free product of a collection of subsemigroups generated by inverses:   
\begin{lem}[Inversion]\label{lem:inversion}
Let $\cS=\langle\cS_1\cup\dots\cup\cS_n\rangle$ be a semigroup of bijections of a set, and let $\cS^{-1}=\{s^{-1}:s\in\cS\}$ and $\cS_i^{-1}$ similarly. Then $\cS^{-1}=\langle\cS_1^{-1}\cup\dots\cup\cS_n^{-1}\rangle$. Moreover, $\cS=\cS_1*\dots*\cS_n$ if and only if $\cS^{-1}=\cS_1^{-1}*\dots*\cS_n^{-1}$.
\end{lem}
 
\begin{proof}
Inversion is an anti-isomorphism $\cS\to\cS^{-1}$ carrying $\cS_i$ to $\cS_i^{-1}$. It sends $\pi(s_1,\dots,s_k)$ to $\pi(s_k^{-1},\dots,s_1^{-1})$, and reversing reduced words is a bijection between reduced words for the two families. So one canonical map is injective if and only if the other is.
\end{proof}
\section{Homotheties}\label{sec:homotheties}

\subsection{Preliminaries}
Throughout this section, $F$ is a field and $V$ is a vector space over $F$. In this subsection, we collect the basic definitions and facts from affine geometry that we need, including short proofs for the convenience of the reader.

\smallskip
\noindent\textbf{Affine maps and homotheties.} Let $\Aff^{\times}(V)$ denote the set of maps $A\colon V\to V$ of the form $A(u)=\rho u+\tau$ with $\rho\in F^\times$ and $\tau\in V$. Given such a map $A$, we call $\rho=\rho(A)$ the \emph{ratio} and $\tau=\tau(A)$ the \emph{translational part} of $A$. A direct computation shows that
\begin{equation}\label{eq:cocycle}
\rho(A\circ B)=\rho(A)\rho(B),\qquad \tau(A\circ B)=\rho(A)\tau(B)+\tau(A)
\end{equation}
for all $A,B\in\Aff^\times(V)$. In particular, $\Aff^\times(V)$ is a group under composition: the identity map has ratio $1$ and translational part $0$, and the inverse of $A$ is the map $u\mapsto\rho(A)^{-1}u-\rho(A)^{-1}\tau(A)$. Moreover, elements of $\Aff^\times(V)$ are determined by their values at any two distinct points.

\begin{lem}[Two-point principle]\label{lem:twopoint}
If $A,B\in\Aff^\times(V)$ agree at two distinct points, then $A=B$.
\end{lem}

\begin{proof}
If $A(x)=B(x)$ and $A(y)=B(y)$ with $x\ne y$, then $\rho(A)(x-y)=A(x)-A(y)=B(x)-B(y)=\rho(B)(x-y)$. So $\rho(A)=\rho(B)$, and then $\tau(A)=A(x)-\rho(A)x=B(x)-\rho(B)x=\tau(B)$.
\end{proof}

A \emph{homothety} of $V$ is an element $A\in\Aff^{\times}(V)$ with $\rho(A)\ne1$. Such a map has a unique fixed point
\[P(A)=\frac{\tau(A)}{1-\rho(A)},\]
which we call the \emph{center} of $A$, and we may rewrite $A$ in terms of its center and ratio as
\[
A(u)=P(A)+\rho(A)\bigl(u-P(A)\bigr).
\]
In particular, for each $P\in V$ and $\rho\in F^\times\setminus\{1\}$ there is exactly one homothety with center $P$ and ratio $\rho$. Moreover, the inverse of the homothety with center $P$ and ratio $\rho$ is the homothety with center $P$ and ratio $\rho^{-1}$. The following lemma shows that centers determine when two homotheties commute.

\begin{lem}\label{lem:commute}
Two homotheties commute if and only if they have the same center. Moreover, an element of $\Aff^\times(V)$ that fixes a point $P$ is determined by its ratio.
\end{lem}

\begin{proof}
Let $P$ and $Q$ be the centers of $A$ and $B$, and suppose $A\circ B=B\circ A$. Then $B(A(Q))=A(B(Q))=A(Q)$, so $A(Q)$ is a fixed point of $B$. By uniqueness of fixed points, $A(Q)=Q$. So $Q$ is a fixed point of $A$, and therefore $Q=P$. Conversely, maps of the form $u\mapsto P+\rho(u-P)$ with $\rho\in F^\times$ commute with one another. Finally, if $A(P)=P$, then $\tau(A)=(1-\rho(A))P$, so $A$ is determined by $\rho(A)$.
\end{proof}

For example, let $e_1,\dots,e_n$ denote the standard basis vectors of $F^n$. Then for $1\leq i\leq n$ and $\rho\in F^\times$, we let $M_{i,\rho}\in\Aff^\times(F^n)$ be the map
\begin{equation}\label{eq:Mi}
M_{i,\rho}(x)=\rho\,x+(1-\rho)\,e_i .
\end{equation}
In other words, $M_{i,\rho}$ scales every coordinate by $\rho$ and then shifts the $i$-th coordinate by $1-\rho$. When $\rho\neq1$, this is the homothety of $F^n$ with center $e_i$ and ratio $\rho$. Moreover, one checks directly that $M_{i,\rho}\circ M_{i,\rho'}=M_{i,\rho\rho'}$ for all $\rho,\rho'\in F^\times$, and so in particular $M_{i,\rho}^{-1}=M_{i,\rho^{-1}}$. These maps play a central role in what follows.

\smallskip
\noindent\textbf{Affine combinations and affine hulls.} An \emph{affine combination} of points $u_1,\dots,u_n\in V$ is a linear combination $\sum_k\lambda_ku_k$ whose coefficients $\lambda_k\in F$ satisfy $\sum_k\lambda_k=1$. Moreover, the \emph{affine hull} of $u_1,\dots,u_n$ is the set of all such combinations:
\[
\cH(u_1,\dots,u_n)=\bigg\{\sum_{k=1}^n\lambda_ku_k\;\bigg\vert\;\ \lambda_1,\dots,\lambda_n\in F\;\,\text{and}\,\; \sum_{k=1}^n\lambda_k=1\bigg\}.
\]
For instance, each $u_k$ lies in $\cH(u_1,\dots,u_n)$, and the affine hull of two distinct points is the line through them. Likewise, since every $x\in F^n$ can be written as $x=\sum_kx_ke_k$, the affine hull of the standard basis vectors of $F^n$ is the hyperplane
\[
\cH^{\textup{std}}:=\cH(e_1,\dots,e_n)=\bigg\{x\in F^n\,:\,\sum_{k=1}^nx_k=1\bigg\}.
\]
Note that each map $M_{i,\rho}$ in \eqref{eq:Mi} maps $\cH^{\textup{std}}$ into itself, since the coordinates of $M_{i,\rho}(x)$ sum to $\rho\sum_kx_k+(1-\rho)$.

Affine hulls play the role in affine geometry that spans play in linear algebra. In particular, just as spans are closed under linear combinations, affine hulls are closed under affine combinations.

\begin{lem}\label{lem:hull}
Let $u_1,\dots,u_n\in V$ and let $w_1,\dots,w_m\in\cH(u_1,\dots,u_n)$. Then every affine combination of $w_1,\dots,w_m$ lies in $\cH(u_1,\dots,u_n)$. In particular, $\cH(w_1,\dots,w_m)\subseteq\cH(u_1,\dots,u_n)$.
\end{lem}

\begin{proof}
For each $1\leq j\leq m$, write $w_j=\sum_k\lambda_{jk}u_k$ with $\sum_k\lambda_{jk}=1$, and let $\mu_1,\dots,\mu_m\in F$ satisfy $\sum_j\mu_j=1$. Then
\[\sum_{j=1}^m\mu_jw_j=\sum_{k=1}^n\Big(\sum_{j=1}^m\mu_j\lambda_{jk}\Big)u_k\qquad\text{and}\qquad \sum_{k=1}^n\sum_{j=1}^m\mu_j\lambda_{jk}=\sum_{j=1}^m\mu_j\sum_{k=1}^n\lambda_{jk}=\sum_{j=1}^m\mu_j=1.\]
Hence $\sum_j\mu_jw_j$ is an affine combination of $u_1,\dots,u_n$, as claimed.
\end{proof}

Moreover, while linear maps commute with linear combinations, affine maps commute with affine combinations. For this reason, affine hulls are the natural objects on which to study the action of affine maps.

\begin{lem}\label{lem:affcomb}
Let $A\in\Aff^\times(V)$, and let $\sum_{k=1}^n\lambda_ku_k$ be an affine combination of $u_1,\dots,u_n\in V$. Then
\[
A\Bigl(\sum_{k=1}^n\lambda_ku_k\Bigr)=\sum_{k=1}^n\lambda_k\,A(u_k).
\]
In particular, $A\big(\cH(u_1,\dots,u_n)\big)=\cH\big(A(u_1),\dots,A(u_n)\big)$.
\end{lem}

\begin{proof}
Write $A(u)=\rho u+\tau$, where $\rho=\rho(A)$ and $\tau=\tau(A)$, and assume that $\lambda_1,\dots,\lambda_n\in F$ satisfy $\sum_{k=1}^n\lambda_k=1$. Then, we compute that  
\[A\Bigl(\sum_{k=1}^n\lambda_ku_k\Bigr)=\rho\sum_{k=1}^n\lambda_ku_k+\tau
=\sum_{k=1}^n\lambda_k(\rho u_k)+\sum_{k=1}^n\lambda_k\tau
=\sum_{k=1}^n\lambda_k(\rho u_k+\tau)=\sum_{k=1}^n\lambda_kA(u_k),\]
as claimed. In particular, $A$ maps $\cH(u_1,\dots,u_n)$ into $\cH(A(u_1),\dots,A(u_n))$. Applying the same argument to $A^{-1}\in\Aff^\times(V)$ and the points $A(u_1),\dots,A(u_n)$ gives the reverse inclusion.
\end{proof}

\smallskip
\noindent\textbf{Affine independence and barycentric coordinates.} Next, we need the analog of linear independence in the affine setting.

\begin{defin}\label{def:aff+indep}
Points $P_1,\dots,P_n\in V$ are said to be \emph{affinely independent} if, whenever $\mu_1,\dots,\mu_n\in F$ satisfy
\[
\sum_{k=1}^n\mu_kP_k=0\ \text{ and }\ \sum_{k=1}^n\mu_k=0,
\]
we have $\mu_1=\dots=\mu_n=0$. 
\end{defin}

Just as linearly independent vectors give coordinates on their span, affinely independent points give coordinates on their affine hull. To see this, for $P_1,\dots,P_n\in V$ consider the map
\begin{equation}\label{eq:bary+map}
\cH^{\textup{std}}\longrightarrow\cH(P_1,\dots,P_n),\qquad x\longmapsto\sum_kx_kP_k. 
\end{equation}
By the definition of the affine hull, this map is surjective, and it sends the standard basis vector $e_k$ to $P_k$. The following lemma characterizes affine independence in several ways, including in terms of this map.
\begin{lem}[Barycentric coordinates]\label{lem:bary}
Let $P_1,\dots,P_n\in V$. Then the following are equivalent:
\begin{enumerate}
\item[\textup{(1)}] The points $P_1,\dots,P_n$ are affinely independent. \vspace{.15cm} 
\item[\textup{(2)}] The vectors $P_2-P_1,\dots,P_n-P_1$ are linearly independent. \vspace{.15cm} 
\item[\textup{(3)}] Every point of $\cH(P_1,\dots,P_n)$ can be written as an affine combination of $P_1,\dots,P_n$ in exactly one way. \vspace{.15cm} 
\item[\textup{(4)}] The map in \eqref{eq:bary+map} is a bijection.
\end{enumerate}
Moreover, when these conditions hold, both the map in \eqref{eq:bary+map} and its inverse commute with affine combinations.
\end{lem}

\begin{proof}
For the equivalence of (1) and (2), note that if $a_2,\dots,a_n\in F$ and we set $\mu_1=-\sum_{k\geq2}a_k$ and $\mu_k=a_k$ for $k\geq2$, then $\sum_k\mu_k=0$ and 
\[\sum_{k=1}^n\mu_kP_k=\sum_{k=2}^na_k(P_k-P_1).\]
Moreover, every $\mu\in F^n$ with $\sum_k\mu_k=0$ arises in this way from $a_k=\mu_k$. Hence, nontrivial linear relations among $P_2-P_1,\dots,P_n-P_1$ correspond to nonzero $\mu$ as in Definition \ref{def:aff+indep}, and so (1) and (2) are equivalent. Next, the equivalence of (3) and (4) follows from the definition of the map in \eqref{eq:bary+map}. As for (1) and (4), if $\sum_kx_kP_k=\sum_kx'_kP_k$ with $x,x'\in\cH^{\textup{std}}$, then $\mu=x-x'$ satisfies $\sum_k\mu_kP_k=0$ and $\sum_k\mu_k=0$. Thus condition (1) implies that the map is injective. Conversely, if $\mu$ satisfies $\sum_k\mu_kP_k=0$ and $\sum_k\mu_k=0$, then $e_1$ and $e_1+\mu$ are two points in $\cH^{\textup{std}}$ that have the same image. In particular, if the map is injective, then $\mu=0$ as desired.

For the final statement, note first that the map in \eqref{eq:bary+map} is the restriction to $\cH^{\textup{std}}$ of the linear map $F^n\to V$, $x\mapsto\sum_kx_kP_k$, and so it commutes with all linear combinations, and in particular with affine ones. Now suppose that conditions (1)--(4) hold. Let $w_1,\dots,w_m\in\cH(P_1,\dots,P_n)$, and let $\mu_1,\dots,\mu_m\in F$ satisfy $\sum_j\mu_j=1$. By (3), we may write $w_j=\sum_k\lambda_{jk}P_k$ for unique $\lambda_j=(\lambda_{j1},\dots,\lambda_{jn})\in\cH^{\textup{std}}$, so that the inverse map sends $w_j$ to $\lambda_j$. Then, as in the proof of Lemma \ref{lem:hull},
\[\sum_{j=1}^m\mu_jw_j=\sum_{k=1}^n\Big(\sum_{j=1}^m\mu_j\lambda_{jk}\Big)P_k,\]
and the coefficient vector $\sum_j\mu_j\lambda_j$ lies in $\cH^{\textup{std}}$. Hence, by uniqueness in (3), the inverse map sends $\sum_j\mu_jw_j$ to $\sum_j\mu_j\lambda_j$, as claimed.
\end{proof}

\begin{rmk} In particular, linearly independent points are necessarily affinely independent. However, the converse is false: $P_1=0$ and $P_2\ne0$ are affinely independent but not linearly independent. Moreover, unlike linear independence, affine independence is invariant under translation, since $\sum_k\mu_k(P_k+u)=\sum_k\mu_kP_k$ whenever $\sum_k\mu_k=0$. 
\end{rmk}

When the conditions of Lemma \ref{lem:bary} hold, the coefficients of a point $u=\sum_k\lambda_kP_k$ are called its \emph{barycentric coordinates} with respect to $P_1,\dots,P_n$. We write
\[
\beta\colon\cH(P_1,\dots,P_n)\longrightarrow \cH^{\textup{std}},\qquad \sum_{k=1}^n\lambda_kP_k\longmapsto(\lambda_1,\dots,\lambda_n),
\]
for the resulting \emph{barycentric isomorphism}, so that $\beta^{-1}(x)=\sum_kx_kP_k$ is the map in \eqref{eq:bary+map}. It sends $P_k$ to $e_k$, and, like its inverse, it commutes with affine combinations by Lemma \ref{lem:bary}.

\subsection{The standard model}
Let $\cS$ be a semigroup generated by a set $G$ of homotheties of $V$. In light of Lemma~\ref{lem:commute}, it is natural to group the generators by their centers. Furthermore, with the ping-pong lemma (Lemma \ref{lem:pingpong}) in mind, we would like an action of $\cS$ in which one can see, from the image of a point, which group of generators acted last. Barycentric coordinates provide exactly such an action.

To make this precise, suppose that the distinct centers $P_1,\dots,P_n$ of the elements of $G$ are affinely independent. To ease notation, we write $\cH=\cH(P_1,\dots,P_n)$ for the affine hull of these centers, and we let $\beta\colon \cH\to \cH^{\textup{std}}$ be the barycentric isomorphism. In order to conjugate $\cS$ by $\beta$, we first check that every element of $\cS$ maps $\cH$ into itself.

\begin{lem}\label{lem:invariant}
Let $A$ be a homothety of $V$ whose center is one of the points $P_1,\dots,P_n$. Then $A(\cH)\subseteq\cH$. Consequently, $s(\cH)\subseteq\cH$ for every $s\in\cS$.
\end{lem}

\begin{proof}
Suppose $A$ has center $P_i$ and ratio $\rho$. For each $k$,
\[
A(P_k)=P_i+\rho(P_k-P_i)=(1-\rho)P_i+\rho P_k ,
\]
which is an affine combination of $P_i$ and $P_k$, and hence lies in $\cH$. Therefore, Lemmas \ref{lem:affcomb} and \ref{lem:hull} imply that $A(\cH)=\cH\big(A(P_1),\dots,A(P_n)\big)\subseteq\cH$. The second statement follows because every $s\in\cS$ is a composition of elements of $G$, each of which maps $\cH$ into itself.
\end{proof}

By Lemma~\ref{lem:invariant}, for each $s\in\cS$ the composition $\beta\circ s|_{\cH}\circ\beta^{-1}$ is a well-defined map from $\cH^{\textup{std}}$ to itself. In other words, we may transport the action of $\cS$ on $\cH$ to an action on $\cH^{\textup{std}}$ by conjugating with $\beta$. From this point of view, the effect of a generator is easy to compute. Let $A\in G$ have center $P_i$ and ratio $\rho$. For $x\in \cH^{\textup{std}}$, Lemma~\ref{lem:affcomb} gives
\[
A\bigl(\beta^{-1}(x)\bigr)=A\Bigl(\sum_kx_kP_k\Bigr)=\sum_kx_k\bigl(P_i+\rho(P_k-P_i)\bigr)=(1-\rho)P_i+\rho\,\beta^{-1}(x).
\]
The right side is an affine combination of $P_i=\beta^{-1}(e_i)$ and $\beta^{-1}(x)$. Applying $\beta$, which also commutes with affine combinations, we see that
\begin{equation}\label{eq:conj}
\beta\circ A\circ \beta^{-1}(x)=\rho\,x+(1-\rho)\,e_i=M_{i,\rho}(x)\qquad(x\in \cH^{\textup{std}}),
\end{equation}
where $M_{i,\rho}$ is as in \eqref{eq:Mi}. So, in barycentric coordinates, every homothety with center $P_i$ becomes the homothety $M_{i,\rho}$ with center $e_i$ and the same ratio. Each generator thus marks the coordinate belonging to its center, which is exactly the bookkeeping that ping-pong arguments require. Moreover, the positions of the centers, and indeed everything about $V$, have disappeared; only the ratios remain. 

Finally, note that although \eqref{eq:conj} only concerns points of $\cH^{\textup{std}}$, the maps $M_{i,\rho}$ are defined on all of $F^n$. It is often convenient to let them act there, since points off $\cH^{\textup{std}}$, such as the origin, make useful base points for ping-pong arguments. With this in mind, we make the following definition.
\begin{defin}\label{def:std+model}
For subsets $R_1,\dots,R_n\subseteq F^\times\setminus\{1\}$, the \emph{standard model} is the semigroup
\[
\cS^{\mathrm{std}}=\cS^{\mathrm{std}}(R_1,\dots,R_n)=\bigl\langle M_{i,\rho}:\ 1\le i\le n,\ \rho\in R_i\bigr\rangle\ \subseteq\ \Aff^\times(F^n),
\]
where the maps $M_{i,\rho}$ are as in \eqref{eq:Mi}, and we write $\cS^{\mathrm{std}}_i=\langle M_{i,\rho}:\rho\in R_i\rangle$ for $1\leq i\leq n$.
\end{defin}

The next theorem confirms that conjugation by $\beta$ loses no information: the standard model is an isomorphic copy of $\cS$.

\begin{thm}\label{thm:model}
Let $n\ge2$, and let $\cS$ be generated by a set $G$ of homotheties of $V$ whose centers form an affinely independent set $\{P_1,\dots,P_n\}$. Let $G_i\subseteq G$ be the set of generators with center $P_i$, let $R_i=\{\rho(A):A\in G_i\}$, and let $\cS_i=\langle G_i\rangle$. Then, the following statements hold:
\vspace{.15cm} 
\begin{enumerate}
\item[\textup{(1)}] There is a semigroup isomorphism $\Phi\colon\cS\to\cS^{\mathrm{std}}(R_1,\dots,R_n)$ with $\Phi(A)=M_{i,\rho(A)}$ for $A\in G_i$ and $\Phi(\cS_i)=\cS_i^{\mathrm{std}}$. Writing $\cH=\cH(P_1,\dots,P_n)$, it satisfies
\[
\Phi(s)|_{\cH^{\textup{std}}}=\beta\circ s|_{\cH}\circ \beta^{-1}\qquad\text{for all }s\in\cS.  \vspace{.15cm} 
\]
\item[\textup{(2)}] Each $\cS_i$ is commutative, and the ratio map $\rho\colon\cS_i\to F^\times$ is injective. Hence $\cS_i$ is isomorphic to the multiplicative semigroup generated by $R_i$.
\vspace{.1cm} 
\end{enumerate}
\end{thm}
\begin{proof}
Every $s\in\cS$ maps $\cH$ into itself by Lemma \ref{lem:invariant}. Thus $c(s):=\beta\circ s|_{\cH}\circ \beta^{-1}$ is a map $\cH^{\textup{std}}\to \cH^{\textup{std}}$, and $s\mapsto c(s)$ is a homomorphism from $\cS$ to the semigroup of self-maps of $\cH^{\textup{std}}$. Moreover, $c(A)=M_{i,\rho(A)}|_{\cH^{\textup{std}}}$ for $A\in G_i$ by \eqref{eq:conj}. Similarly, $r(t):=t|_{\cH^{\textup{std}}}$ defines a homomorphism from $\cS^{\mathrm{std}}$ to the self-maps of $\cH^{\textup{std}}$, with $r(M_{i,\rho})=M_{i,\rho}|_{\cH^{\textup{std}}}$. The images $c(\cS)$ and $r(\cS^{\mathrm{std}})$ are generated by the same maps, so they are equal.

Both $c$ and $r$ are injective. If $c(s)=c(s')$, then $s$ and $s'$ agree on $\cH$, which contains the distinct points $P_1$ and $P_2$. So $s=s'$ by Lemma~\ref{lem:twopoint}. Likewise, if $r(t)=r(t')$, then $t$ and $t'$ agree at $e_1\ne e_2$, so $t=t'$. Therefore $\Phi:=r^{-1}\circ c\colon\cS\to\cS^{\mathrm{std}}$ is an isomorphism. By construction, $\Phi(A)=M_{i,\rho(A)}$ for $A\in G_i$, so $\Phi(\cS_i)=\cS_i^{\mathrm{std}}$, and $\Phi(s)|_{\cH^{\textup{std}}}=c(s)$. This proves (1).

For (2), every element of $\cS_i$ fixes $P_i$, and so it is determined by its ratio by Lemma~\ref{lem:commute}. In particular, every element of $\cS_i$ has the form $u\mapsto P_i+\rho(u-P_i)$ for some $\rho\in F^\times$, and maps of this form commute with one another. Hence $\cS_i$ is commutative and the ratio map $\rho\colon\cS_i\to F^\times$ is injective.
\end{proof}

\begin{rmk} Theorem~\ref{thm:model} shows that the isomorphism type of $\cS$, together with its subsemigroups $\cS_i$, depends only on the ratio sets $R_1,\dots,R_n$. In particular, whether $\cS\cong\cS_1*\dots*\cS_n$ is a question about $\cS^{\mathrm{std}}(R_1,\dots,R_n)$ alone.
\end{rmk}
\subsection{Free semigroups}
We now combine our work on standard models with ping-pong arguments to prove some structural results for semigroups of homotheties. We begin with the test for free semigroups stated in the introduction, which we restate here for convenience.
\begin{restatedthm}{thm:free+homotheties}\ThmFreeHomothetiesBody\end{restatedthm}
\begin{proof} Since the centers $P_1,\dots,P_r$ are affinely independent, they are distinct. Hence, Theorem \ref{thm:model}, applied with $G=\{A_1,\dots,A_r\}$ and $G_i=\{A_i\}$, gives an isomorphism from $\mathcal{S}$ to the standard model $\cS^{\mathrm{std}}(\{\rho_1\},\dots,\{\rho_r\})=\langle M_{1,\rho_1},\dots,M_{r,\rho_r}\rangle$ sending $A_i$ to $M_{i,\rho_i}$. Therefore, it suffices to show that $\langle M_{1,\rho_1},\dots,M_{r,\rho_r}\rangle$ is a free semigroup of rank $r\geq2$. From here we proceed in cases. 

Suppose first that $F$ is an ordered field, that $\rho_1,\dots,\rho_r>0$, and that $\rho_i^{-1}+\rho_j^{-1}\leq 1$ for all $i\neq j$. From here, let $\sigma_i=1/\rho_i>0$ and let $N_{i}=M_{i,\rho_i}^{-1}$. Then since $M_{i,\rho_i}^{-1}=M_{i,\rho_i^{-1}}$, we see that $N_i(x)=\sigma_ix+(1-\sigma_i)e_i$. In particular, each $N_i$ maps $\cH^{\textup{std}}$ into itself. Now define the ping-pong sets,  
\[X:=\{x\in \cH^{\textup{std}}\,: x_k>0\;\text{for all $k$}\},\qquad X_i:=\{x\in X\,:\, x_i>1-\sigma_i\}.\]
Note that $(1/r, \dots,1/r)\in X$ so $X\neq\varnothing$. For $x\in X$, we see that $N_i(x)_k=\sigma_ix_k>0$ for $k\neq i$ and that  $N_i(x)_i=\sigma_ix_i+1-\sigma_i>1-\sigma_i>0$. Thus, $N_i(X)\subseteq X_i$. On the other hand, if $x\in X_i\cap X_j$ for $i\neq j$, then
\[1=\sum_{k=1}^r x_k\geq x_i+x_j>(1-\sigma_i)+(1-\sigma_j)\geq 1,\]
a contradiction. Moreover, each $N_i$ is injective on $X$, and any nonempty word in the $N_i$ has ratio less than $1$ by \eqref{eq:cocycle}, since each $\sigma_i<1$ (indeed, $\sigma_i+\sigma_j\leq1$ and $\sigma_j>0$ for any $j\neq i$). In particular, no such word is the identity of $F^r$, and so it is not the identity on $X$ by Lemma \ref{lem:twopoint}, since $X$ contains more than one point. Hence, Lemma \ref{lem:pingpong-free} implies that $\langle N_1,\dots N_r\rangle$ is free of rank $r\geq2$. But then Lemma \ref{lem:inversion} implies that $\langle M_{1,\rho_1},\dots,M_{r,\rho_r}\rangle$ is also free of rank $r\geq2$ as claimed.      

Now suppose that $(F,|\cdot|)$ is non-archimedean and that $|\rho_i|<1$ for all $1\leq i\leq r$. Define 
\[X:=\{x\in F^r\,:\,|x_k|\leq 1\;\text{for all $k$}\}, \qquad X_i:=\{x\in X\,:\, |x_i-1|<1\;\text{and}\;|x_k|<1\;\text{for all $k\neq i$}\}.\]
In particular, $X\neq\varnothing$ since $0\in X$. Moreover, if $x\in X_i\cap X_j$ for some $i\neq j$, then both
\[|x_i|<1\qquad \text{and}\qquad |x_i-1|<1.\]
But then the ultrametric inequality, which is an equality when components have distinct absolute values, implies that $|x_i-1|=\max\{|x_i|,|1|\}=|1|<1$, a contradiction. Hence distinct $X_i$'s are disjoint.

Next, we check that each $M_i:=M_{i,\rho_i}$ maps $X$ into $X_i$. Let $x\in X$. Then for $k\neq i$, we have that $M_i(x)_k=\rho_ix_k$, and so $|M_i(x)_k|=|\rho_i|\,|x_k|\leq|\rho_i|<1$. As for the $i$-th coordinate, we compute that
\[M_i(x)_i-1=\rho_ix_i+(1-\rho_i)-1=\rho_i(x_i-1).\]
Hence the ultrametric inequality implies that 
\[|M_i(x)_i-1|=|\rho_i|\,|x_i-1|\leq|\rho_i|\max\{|x_i|,|1|\}\leq|\rho_i|<1,\] and therefore also that $|M_i(x)_i|\leq\max\{|M_i(x)_i-1|,|1|\}=1$. In particular, $M_i(x)\in X_i$, and so $M_i(X)\subseteq X_i\subseteq X$. Finally, each $M_i$ is injective, since it is invertible. Moreover, by \eqref{eq:cocycle}, the ratio of a nonempty word in $M_1,\dots,M_r$ is a nonempty product of the $\rho_i$, and so it has absolute value less than $1$. In particular, no such word equals the identity of $F^r$. On the other hand, $X$ contains the distinct points $0$ and $e_1$, so a word that restricts to the identity on $X$ must be the identity of $F^r$ by Lemma \ref{lem:twopoint}. Thus no nonempty word in the $M_i$ equals $\mathrm{id}_X$, and Lemma \ref{lem:pingpong-free} implies that $\langle M_1,\dots,M_r\rangle$ is free of rank $r\geq2$.

Lastly, suppose that $|\rho_i|>1$ for all $1\leq i\leq r$. Then $M_{i,\rho_i}^{-1}=M_{i,\rho_i^{-1}}$ and $|\rho_i^{-1}|<1$ for all $1\leq i\leq r$. In particular, the previous case implies that $\langle M_{1,\rho_1}^{-1},\dots,M_{r,\rho_r}^{-1}\rangle$ is free of rank $r\geq2$. But then Lemma \ref{lem:inversion} implies that $\langle M_{1,\rho_1},\dots,M_{r,\rho_r}\rangle$ is also free of rank $r\geq2$, as claimed. 
\end{proof}
\begin{rmk}\label{rmk:free+homotheties+sharp} We make a few notes about the conditions in Theorem \ref{thm:free+homotheties}. First, let $F=\mathbb{R}$, let $V=F^2$, and let $A_i(u)=M_{i,\varphi}(u)=\varphi u+(1-\varphi)e_i$ for $i=1,2$ where $\varphi$ is the golden ratio satisfying $\varphi^2=\varphi+1$. Then one may check that 
\[A_1\circ A_1\circ A_2=A_2\circ A_2\circ A_1,\]
and $\mathcal{S}=\langle A_1,A_2\rangle$ is not free of rank $2$. In particular, assuming $F$ is ordered and that the ratios $\rho_i>0$ are all positive, one cannot simply drop the condition that $\rho_i^{-1}+\rho_j^{-1}\leq 1$ in part (1) of Theorem \ref{thm:free+homotheties}.

Second, let $F=\QQ$ with the $2$-adic absolute value $|\cdot|_2$, let $V=F^2$, and let $A_1=M_{1,2}$ and $A_2=M_{2,1/2}$. Then $A_1\circ A_2$ and $A_2\circ A_1$ both have ratio $2\cdot\frac{1}{2}=1$, so they are translations, and hence they commute. Therefore
\[A_1\circ A_2\circ A_2\circ A_1=A_2\circ A_1\circ A_1\circ A_2,\]
and $\mathcal{S}=\langle A_1,A_2\rangle$ is not free of rank $2$. Since $|2|_2<1<|1/2|_2$, this shows that the condition in part (2) of Theorem \ref{thm:free+homotheties}, that the ratios lie on the same side of $1$, cannot be dropped.
\end{rmk}
\begin{rmk}\label{rmk:free+homotheties+literature} We mention some related results. When $F=\mathbb{R}$ and $r=2$, part (1) of Theorem \ref{thm:free+homotheties} recovers a result of Kolpakov and Talambutsa \cite[Theorem 2]{KolpakovTalambutsa2022}, who showed that two affine maps of the real line with positive slopes $a$ and $c$ satisfying $a^{-1}+c^{-1}\leq1$ either commute or generate a free semigroup. Moreover, for affine maps of $\QQ$ with integer ratios $\rho_i\geq2$ and rational translational parts, a counting argument shows that the stronger condition $\sum_i\rho_i^{-1}\leq1$ is necessary for freeness; see \cite{Klarner1982} and \cite[Theorem 3]{KolpakovTalambutsa2022}. Finally, for ping-pong arguments for semigroups of affine maps over local fields, compare to \cite{AounMallahiKarai2026}.
\end{rmk}
\subsection{Free products of subsemigroups}
Next, we would like to prove results that ensure that a given finitely generated semigroup $\mathcal{S}$ of homotheties is a free product of \emph{subsemigroups} $\mathcal{S}_i$, where the $\mathcal{S}_i$ are not necessarily assumed to be cyclic (i.e., generated by a single element). To begin, we recall that since homotheties with a common center commute, it makes sense to group generators by their center and so study when $\mathcal{S}$ is a free product of free commutative semigroups. In particular, with this idea, Theorem \ref{thm:model}, and Lemma \ref{lem:pingpong} in mind, we can ask what conditions on the \emph{ratios} of the generators force $\mathcal{S}$ to be a free product. 

It is worth mentioning that some condition on the ratios of the generators, even stronger than simply those given in Theorem \ref{thm:free+homotheties} for cyclic subsemigroups, is indeed necessary. To see this, consider the semigroup $\mathcal{S}=\langle M_{1,2},M_{2,3},M_{2,5}\rangle$, where the maps $M_{i,\rho}$ are as in \eqref{eq:Mi}, here with $n=2$. Then, grouping the generators of $\mathcal{S}$ by common center, we obtain subsemigroups $\mathcal{S}_1=\langle M_{1,2} \rangle$ and $\mathcal{S}_2=\langle M_{2,3}, M_{2,5}\rangle$, which are both commutative. In particular, with the framing in the previous paragraph, we would like to know if $\mathcal{S}$ is the free product $\mathcal{S}_1*\mathcal{S}_2$. However, this is not the case, since     
\[M_{1,2}\circ M_{1,2}\circ M_{2,3}\circ M_{2,5}\circ M_{1,2}\circ M_{2,3}=M_{2,3}\circ M_{2,3}\circ M_{1,2}\circ M_{1,2}\circ M_{1,2}\circ M_{2,5}.\]
On the other hand, using several non-archimedean places simultaneously to distinguish the elements of $\mathcal{S}_i$ with a common center, we can prove the following result for detecting free products of subsemigroups, which we restate from the introduction.
\begin{restatedthm}{thm:free+products+subsemigroups}\ThmFreeProductsBody\end{restatedthm}
\begin{proof}
If $n=1$, there is nothing to prove, so we may assume that $n\geq2$. In particular, the affinely independent points $P_1,\dots,P_n$ are distinct.

Suppose first that conditions (1)--(4) hold. We begin by using Theorem \ref{thm:model} to replace $\mathcal{S}$ with its standard model. To do this, we apply Theorem \ref{thm:model} with the generating set $G=\mathcal{S}_1\cup\dots\cup\mathcal{S}_n$. By condition (1), $G$ generates $\mathcal{S}$, and by condition (2), the centers of the elements of $G$ form the affinely independent set $\{P_1,\dots,P_n\}$. Moreover, since $P_1,\dots,P_n$ are distinct, the set $G_i$ of elements of $G$ with center $P_i$ is exactly $\mathcal{S}_i$. In particular, $\langle G_i\rangle=\mathcal{S}_i$, and the corresponding ratio set is $R_i=\{\rho(s):s\in\mathcal{S}_i\}$. Hence, part (1) of Theorem \ref{thm:model} gives an isomorphism 
\[\Phi\colon\mathcal{S}\to\mathcal{S}^{\mathrm{std}}:=\mathcal{S}^{\mathrm{std}}(R_1,\dots,R_n)\qquad\text{with}\qquad \Phi(\mathcal{S}_i)=\mathcal{S}_i^{\mathrm{std}}\;\;\text{for all $i$}.\]
Since $\Phi$ maps each $\mathcal{S}_i$ onto $\mathcal{S}_i^{\mathrm{std}}$, applying $\Phi$ letter by letter gives a bijection from reduced words for $\mathcal{S}_1,\dots,\mathcal{S}_n$ to reduced words for $\mathcal{S}_1^{\mathrm{std}},\dots,\mathcal{S}_n^{\mathrm{std}}$, and this bijection is compatible with the canonical maps to $\mathcal{S}$ and $\mathcal{S}^{\mathrm{std}}$. Therefore, $\mathcal{S}=\mathcal{S}_1*\dots*\mathcal{S}_n$ if and only if $\mathcal{S}^{\mathrm{std}}=\mathcal{S}_1^{\mathrm{std}}*\dots*\mathcal{S}_n^{\mathrm{std}}$, and so it suffices to prove the latter.

Next, we translate conditions (3) and (4) into conditions on the ratio sets $R_i$. Since $\mathcal{S}_i$ is a semigroup, $R_i$ is closed under multiplication by \eqref{eq:cocycle}. Moreover, $M_{i,\rho}\circ M_{i,\rho'}=M_{i,\rho\rho'}$ for all $\rho,\rho'\in F^\times$, and hence 
\[\mathcal{S}_i^{\mathrm{std}}=\{M_{i,\rho}\,:\,\rho\in R_i\}.\]
Finally, conditions (3) and (4) imply that $|\rho|_v<1$ for all $\rho\in R_i$ and all $v\in\Sigma$, and that the map $R_i\to\mathbb{R}^{|\Sigma|}$ given by $\rho\mapsto(|\rho|_v)_{v\in\Sigma}$ is injective.

We now verify that $\mathcal{S}^{\mathrm{std}}=\mathcal{S}_1^{\mathrm{std}}*\dots*\mathcal{S}_n^{\mathrm{std}}$ using Lemma \ref{lem:pingpong} for the action of $\mathcal{S}^{\mathrm{std}}$ on $X=F^n$. To do this, we define the ping-pong sets
\[X_i:=\big\{x\in F^n\,:\, |x_i-1|_v<1\;\text{and}\;|x_k|_v<1\;\text{for all $k\neq i$ and all $v\in\Sigma$}\big\}\]
for $1\leq i\leq n$, and we take the base point $x_0=0$. Note that $x_0\notin X_i$, since $|0-1|_v=1$ and $\Sigma\neq\varnothing$. Moreover, if $x\in X_i\cap X_j$ for some $i\neq j$ and $v\in\Sigma$, then $|x_i|_v<1$ and $|x_i-1|_v<1$, and so the ultrametric inequality implies that $1=|x_i-(x_i-1)|_v<1$, a contradiction. Hence distinct $X_i$'s are disjoint.

As in Lemma \ref{lem:pingpong}, let $Y_i=\{x_0\}\cup\bigcup_{j\neq i}X_j$. We first record a simple observation: if $y\in Y_i$ and $v\in\Sigma$, then 
\begin{equation}\label{eq:Yi}
|y_k|_v\leq1\;\;\text{for all $k$},\qquad \text{and}\qquad |y_i-1|_v=1.
\end{equation}
Indeed, this is clear for $y=0$. On the other hand, if $y\in X_j$ for some $j\neq i$, then $|y_k|_v<1$ for $k\neq j$ and $|y_j|_v\leq\max\{|y_j-1|_v,|1|_v\}=1$. In particular, $|y_i|_v<1$, and so $|y_i-1|_v=1$ by the ultrametric inequality, which is an equality when the terms have distinct absolute values.  

Now let $\rho\in R_i$ and let $y\in Y_i$. Then $M_{i,\rho}(y)=\rho y+(1-\rho)e_i$, and so 
\[M_{i,\rho}(y)_k=\rho y_k\;\;\text{for $k\neq i$},\qquad\text{and}\qquad M_{i,\rho}(y)_i-1=\rho(y_i-1).\]
Hence $|\rho|_v<1$ and \eqref{eq:Yi} imply that $|M_{i,\rho}(y)_k|_v\leq|\rho|_v<1$ for $k\neq i$ and that $|M_{i,\rho}(y)_i-1|_v=|\rho|_v<1$ for all $v\in\Sigma$. Thus $M_{i,\rho}(y)\in X_i$, and so $\mathcal{S}_i^{\mathrm{std}}\cdot Y_i\subseteq X_i$. This verifies condition (1) of Lemma \ref{lem:pingpong}. 

As for condition (2) of Lemma \ref{lem:pingpong}, suppose that $M_{i,\rho}(y)=M_{i,\rho'}(y')$ for some $\rho,\rho'\in R_i$ and some $y,y'\in Y_i$. Then comparing $i$-th coordinates as above, we see that
\[\rho(y_i-1)=\rho'(y'_i-1).\]
Taking absolute values and applying \eqref{eq:Yi}, we deduce that $|\rho|_v=|\rho'|_v$ for all $v\in\Sigma$. Therefore $\rho=\rho'$ by the injectivity noted above. But then $y=y'$, since $M_{i,\rho}$ is injective. Hence the map $\mathcal{S}_i^{\mathrm{std}}\times Y_i\to X$ is injective, and Lemma \ref{lem:pingpong} implies that $\mathcal{S}^{\mathrm{std}}=\mathcal{S}_1^{\mathrm{std}}*\dots*\mathcal{S}_n^{\mathrm{std}}$. Thus $\mathcal{S}=\mathcal{S}_1*\dots*\mathcal{S}_n$ as claimed.

Lastly, suppose that $|\rho(s)|_v>1$ for all $v\in\Sigma$ and all $s\in\mathcal{S}$. By Lemma \ref{lem:inversion}, $\mathcal{S}^{-1}=\langle\mathcal{S}_1^{-1}\cup\dots\cup\mathcal{S}_n^{-1}\rangle$, and it suffices to show that $\mathcal{S}^{-1}=\mathcal{S}_1^{-1}*\dots*\mathcal{S}_n^{-1}$. To do this, we check that $\mathcal{S}^{-1}$ and $\mathcal{S}_1^{-1},\dots,\mathcal{S}_n^{-1}$ satisfy conditions (1)--(4). Condition (1) was just noted. For $s\in\mathcal{S}_i$, the inverse $s^{-1}$ fixes $P_i$ and has ratio $\rho(s)^{-1}\neq1$, so $s^{-1}$ is a homothety with center $P_i$. This gives condition (2). Next, $|\rho(s^{-1})|_v=|\rho(s)|_v^{-1}<1$ for all $v\in\Sigma$ and all $s\in\mathcal{S}$, which gives condition (3). Finally, the map $s^{-1}\mapsto\big(|\rho(s^{-1})|_v\big)_{v\in\Sigma}=\big(|\rho(s)|_v^{-1}\big)_{v\in\Sigma}$ on $\mathcal{S}_i^{-1}$ is the composition of the bijection $\mathcal{S}_i^{-1}\to\mathcal{S}_i$, $s^{-1}\mapsto s$, the injective map in condition (4) for $\mathcal{S}_i$, and coordinatewise inversion on $(\mathbb{R}_{>0})^{|\Sigma|}$. Hence it is injective, which gives condition (4). Therefore, the previous case implies that $\mathcal{S}^{-1}=\mathcal{S}_1^{-1}*\dots*\mathcal{S}_n^{-1}$, and so $\mathcal{S}=\mathcal{S}_1*\dots*\mathcal{S}_n$ by Lemma \ref{lem:inversion}.
\end{proof}

We end this section with an explicit example of a free product of free commutative semigroups. As a reminder, $\mathcal{A}(k)$ denotes the free commutative semigroup of rank $k$, which we may identify with the set $\mathbb{Z}_{\geq0}^k\setminus\{0\}$ with the operation of addition.

\begin{example}\label{ex:A2A3}
Let $F=V=\QQ$, and for $\rho\in\QQ^\times\setminus\{1\}$ let
\[g_\rho(x)=\rho x\qquad\text{and}\qquad h_\rho(x)=\rho(x-1)+1\]
be the homotheties of $\QQ$ with ratio $\rho$ and centers $0$ and $1$, respectively. We claim that the semigroup
\[\cS=\langle g_{60},\,g_{90},\,h_{60},\,h_{90},\,h_{150}\rangle\]
is isomorphic to $\mathcal{A}(2)*\mathcal{A}(3)$. To see this, let $\cS_1=\langle g_{60},g_{90}\rangle$ and $\cS_2=\langle h_{60},h_{90},h_{150}\rangle$, and let $\Sigma$ consist of the $2$-adic, $3$-adic, and $5$-adic places of $\QQ$. We check the conditions of Theorem \ref{thm:free+products+subsemigroups}. Conditions (1) and (2) are clear, since the centers $0$ and $1$ are distinct and hence affinely independent. Next, the ratio of every element of $\cS$ is a product of the numbers
\[60=2^2\cdot3\cdot5,\qquad 90=2\cdot3^2\cdot5,\qquad 150=2\cdot3\cdot5^2,\]
each of which is divisible by $2\cdot3\cdot5$. Hence $|\rho(s)|_p<1$ for all $s\in\cS$ and $p\in\{2,3,5\}$, which gives condition (3). As for condition (4), since $\cS_2$ is commutative, every $s\in\cS_2$ can be written as $s=h_{60}^a\circ h_{90}^b\circ h_{150}^c$ for some $(a,b,c)\in\mathbb{Z}_{\geq0}^3\setminus\{0\}$. Then
\[\big(v_2(\rho(s)),\,v_3(\rho(s)),\,v_5(\rho(s))\big)=(2a+b+c,\;a+2b+c,\;a+b+2c),\]
and the matrix 
\[\begin{bmatrix}2&1&1\\1&2&1\\1&1&2\end{bmatrix}\] 
has determinant $4\neq0$. Therefore the absolute values $|\rho(s)|_p=p^{-v_p(\rho(s))}$ for $p\in\{2,3,5\}$ determine $(a,b,c)$, and hence they determine $s$. The same argument with $c=0$ applies to $\cS_1$, and so condition (4) holds. Thus Theorem \ref{thm:free+products+subsemigroups} implies that $\cS=\cS_1*\cS_2$. 

Finally, the argument above also shows that the map $\mathbb{Z}_{\geq0}^3\setminus\{0\}\to\cS_2$ given by $(a,b,c)\mapsto h_{60}^a\circ h_{90}^b\circ h_{150}^c$ is a bijection. Moreover, since $\cS_2$ is commutative, this map is also a homomorphism, and so $\cS_2\cong\mathcal{A}(3)$. Likewise, $\cS_1\cong\mathcal{A}(2)$. Therefore $\cS\cong\mathcal{A}(2)*\mathcal{A}(3)$, as claimed.
\end{example}
\section{Monomials}\label{sec:monomials}
We now turn to the study of semigroups of monomials in one variable under composition. In particular, we begin with the simple observation that one may associate a semigroup of homotheties with such a semigroup of monomials, and so we may use the results of the previous section to understand them.     
\subsection{The linear action}\label{subsec:linear+action}
Let $K$ be a field and let $\Mon(K)=\{cz^d\,:\, c\in K^\times,d\geq1\}$ be the set of monomials (in the variable $z$) over $K$. Given $f(z)=cz^d\in\Mon(K)$, we set $\lc(f)=c$ and $\deg(f)=d$ to be the leading coefficient and degree of $f$, respectively. Then since $(c_1z^{d_1})\circ (c_2z^{d_2})=c_1c_2^{d_1}z^{d_1d_2}$, we have that  
\begin{equation}\label{eq:monomial+comp} 
\lc(f\circ g)=\lc(f)\lc(g)^{\deg(f)}\qquad\text{and}\qquad \deg(f\circ g)=\deg(f)\deg(g).
\end{equation}
Now for a semigroup $\mathcal{M}\subseteq \Mon(K)$ under composition, we let $\Gamma(\mathcal{M})\subseteq K^\times$ denote the subgroup generated by the leading coefficients of the elements of $\mathcal{M}$. In particular, we note that if $\mathcal{M}=\langle c_1z^{d_1},\dots,c_rz^{d_r}\rangle$, then it follows from \eqref{eq:monomial+comp} that 
\[\Gamma(\mathcal{M})=\big\{c_1^{t_1}\cdots c_r^{t_r}\,:\,t_1,\dots,t_r\in\mathbb{Z}\big\}\] is the set of products of integral powers of the leading coefficients of the generators of $\mathcal{M}$. Moreover, since $\Gamma=\Gamma(\mathcal{M})$ is an abelian group, we can tensor with $\mathbb{Q}$ to create a vector space \[V=V(\mathcal{M}):=\Gamma(\mathcal{M})\otimes_{\mathbb{Z}}\mathbb{Q}\] over the rational numbers. In particular, we note that the semigroup $\mathcal{M}$ acts naturally on $V(\mathcal{M})$ via homotheties (when $\mathcal{M}$ contains no linear monomials). Explicitly, for $f\in\mathcal{M}$ we let $A_f\in\Aff^{\times}(V)$ be the map given by
\begin{equation}\label{eq:monomial+Af}
A_f(u)=\deg(f)u+\big(\lc(f)\otimes1\big)\qquad\text{for $u\in V$},
\end{equation}
so that $A_f$ is a homothety with ratio $\deg(f)$ whenever $\deg(f)\geq2$. Moreover, we set
\[\mathcal{S}(\mathcal{M}):=\{A_f\,:\, f\in\mathcal{M}\}\qquad\text{and}\qquad\mathcal{D}(\mathcal{M}):=\{\deg(f)\,:\, f\in\mathcal{M}\},\]
where we view $\mathcal{D}(\mathcal{M})$ as a semigroup under multiplication.
\begin{lem}\label{lem:monomial+action}
Let $K$ be a field and let $\mathcal{M}\subseteq\Mon(K)$ be a semigroup under composition. Then the following statements hold:
\begin{enumerate}
\item[\textup{(1)}] For all $f,g\in\mathcal{M}$, we have that
\[A_{f\circ g}=A_f\circ A_g.\]
In particular, the map $\mathcal{M}\rightarrow \mathcal{S}(\mathcal{M})$ given by $f\mapsto A_f$ is a surjective semigroup homomorphism.
\vspace{.2cm} 
\item[\textup{(2)}] If $\Gamma(\mathcal{M})$ is nontrivial and torsion-free, then $\mathcal{M}\rightarrow \mathcal{S}(\mathcal{M})$ is an isomorphism.
\vspace{.2cm}
\item[\textup{(3)}] The map $\mathcal{M}\rightarrow \mathcal{D}(\mathcal{M})$ given by $f\mapsto \deg(f)$ is a surjective semigroup homomorphism. 
\vspace{-.2cm} 
\item[\textup{(4)}] If $\mathcal{M}$ is commutative, $\Gamma(\mathcal{M})$ is torsion-free, and $\deg(f)\geq2$ for all $f\in\mathcal{M}$, then $\mathcal{M}\rightarrow \mathcal{D}(\mathcal{M})$ is an isomorphism.
\end{enumerate}
\end{lem}
\begin{proof}
We begin with some notation and basic observations. For $f\in\mathcal{M}$, write $c_f=\lc(f)$. Then, since we write $V$ additively, we have $(c\otimes1)+(c'\otimes1)=cc'\otimes1$ and $n(c\otimes1)=c^n\otimes1$ for all $c,c'\in\Gamma(\mathcal{M})$ and $n\in\mathbb{Z}$.

For statement (1), let $f,g\in\mathcal{M}$ and $u\in V$. Then \eqref{eq:monomial+comp} implies that
\[A_f\big(A_g(u)\big)=\deg(f)\big(\deg(g)u+c_g\otimes1\big)+c_f\otimes1=\deg(f)\deg(g)u+\big(c_fc_g^{\deg(f)}\big)\otimes1=A_{f\circ g}(u).\]
Hence $f\mapsto A_f$ is a semigroup homomorphism, and it is surjective onto $\mathcal{S}(\mathcal{M})$ by definition. Likewise, statement (3) follows immediately from the fact that degrees are multiplicative \eqref{eq:monomial+comp}.

For statement (2), it suffices to show that $f\mapsto A_f$ is injective. Note first that the kernel of the map $\Gamma(\mathcal{M})\to V$ given by $c\mapsto c\otimes 1$ is the torsion subgroup of $\Gamma(\mathcal{M})$. Hence, this map is injective by our assumption that $\Gamma(\mathcal{M})$ is torsion-free. In particular, $V\neq0$, since $\Gamma(\mathcal{M})$ is nontrivial. Now suppose that $A_f=A_g$, and choose $u\in V$ with $u\neq0$. Then $\deg(f)u=A_f(u)-A_f(0)=A_g(u)-A_g(0)=\deg(g)u$, so that $\deg(f)=\deg(g)$. Moreover, $c_f\otimes1=A_f(0)=A_g(0)=c_g\otimes1$, so that $c_f=c_g$. Therefore $f=g$ as desired.

For statement (4), assume that $\mathcal{M}$ is commutative. It suffices to show that $f\mapsto\deg(f)$ is injective. Suppose that $f,g\in\mathcal{M}$ satisfy $\deg(f)=\deg(g)=d$. Then, since $\mathcal{M}$ is commutative, $f\circ g=g\circ f$, and so \eqref{eq:monomial+comp} implies that $c_fc_g^d=c_gc_f^d$. Hence $(c_f/c_g)^{d-1}=1$. But $d\geq2$ and $c_f/c_g\in\Gamma(\mathcal{M})$, which is torsion-free. Therefore, $c_f=c_g$, and so $f=g$ as desired.
\end{proof}
\begin{rmk} The extra hypotheses in (2) and (4) cannot be dropped. For example, if $\mathcal{M}=\langle z^2,z^3\rangle$, then $\Gamma(\mathcal{M})$ is trivial, so $V=0$ and $\mathcal{S}(\mathcal{M})$ consists of a single map. Likewise, if $K=\QQ$ and $\mathcal{M}=\langle 2z,3z\rangle$, then $\mathcal{M}$ is commutative and $\Gamma(\mathcal{M})$ is torsion-free, but $\mathcal{M}\to\mathcal{D}(\mathcal{M})=\{1\}$ is not injective. Finally, for the torsion-free hypotheses, if $K=\QQ$ and $\mathcal{M}=\langle z^3,-z^3\rangle$, then $\mathcal{M}$ is commutative and $\Gamma(\mathcal{M})=\{\pm1\}$ is nontrivial, but $\Gamma(\mathcal{M})$ is torsion, so $V=0$. In particular, the distinct elements $z^3$ and $-z^3$ have the same image under both of the maps $\mathcal{M}\to\mathcal{S}(\mathcal{M})$ and $\mathcal{M}\to\mathcal{D}(\mathcal{M})$. On the other hand, commutativity is not needed in (2).
\end{rmk}
Next, for $f\in\mathcal{M}$ with $\deg(f)\geq2$, we define $P(f):=P(A_f)\in V(\mathcal{M})$ to be the center of the corresponding homothety. Explicitly,
\begin{equation}\label{eq:monomial+center}
P(f)=\frac{\lc(f)\otimes1}{1-\deg(f)}=-\frac{1}{\deg(f)-1}\,\big(\lc(f)\otimes1\big).
\end{equation}
Since the results of the previous section require affinely independent centers, it is useful to translate this condition into one on leading coefficients and degrees. Namely, the centers of $f_1,\dots,f_r$ are affinely independent precisely when the leading coefficients become multiplicatively independent after twisting by suitable powers of a new variable.
\begin{prop}\label{prop:centers+indep}
Let $f_1,\dots,f_r\in\Mon(K)$ with $\deg(f_i)\geq2$, let $\mathcal{M}=\langle f_1,\dots,f_r\rangle$, and write $c_i=\lc(f_i)$ and $d_i=\deg(f_i)$. Then the following are equivalent:
\begin{enumerate}
\item[\textup{(1)}] The centers $P(f_1),\dots,P(f_r)\in V(\mathcal{M})$ are affinely independent.
\vspace{.15cm}
\item[\textup{(2)}] If $t_1,\dots,t_r\in\mathbb{Z}$ satisfy $c_1^{t_1}\cdots c_r^{t_r}=1$ and $\sum_{i=1}^rt_i(d_i-1)=0$, then $t_1=\dots=t_r=0$.
\vspace{.15cm}
\item[\textup{(3)}] The rational functions $f_1(z)/z,\dots,f_r(z)/z$ are multiplicatively independent in $K(z)^\times$.
\end{enumerate}
Moreover, $P(f_1),\dots,P(f_r)$ are linearly independent if and only if $c_1,\dots,c_r$ are multiplicatively independent in $K^\times$.
\end{prop}
\begin{proof}
Let $u_i=c_i\otimes1\in V(\mathcal{M})$, so that $P(f_i)=-u_i/(d_i-1)$ by \eqref{eq:monomial+center}. We first note that for $t\in\mathbb{Z}^r$, we have $\sum_it_iu_i=0$ if and only if $c_1^{t_1}\cdots c_r^{t_r}$ is a root of unity. Indeed, $\sum_it_iu_i=(c_1^{t_1}\cdots c_r^{t_r})\otimes1$, and the kernel of the map $\Gamma(\mathcal{M})\to V(\mathcal{M})$, $c\mapsto c\otimes1$, is the torsion subgroup of $\Gamma(\mathcal{M})$. Moreover, if $c_1^{t_1}\cdots c_r^{t_r}$ is a root of unity of order $m$, then $c_1^{mt_1}\cdots c_r^{mt_r}=1$.

Now suppose that $\mu_1,\dots,\mu_r\in\QQ$ satisfy $\sum_i\mu_iP(f_i)=0$ and $\sum_i\mu_i=0$. Then setting $t_i=\mu_i/(d_i-1)$, these conditions become
\[\sum_{i=1}^rt_iu_i=0\qquad\text{and}\qquad\sum_{i=1}^rt_i(d_i-1)=0.\]
Conversely, any $t\in\QQ^r$ satisfying the conditions above arises in this way from $\mu_i=t_i(d_i-1)$. Moreover, $\mu=0$ if and only if $t=0$, since each $d_i\geq2$, and after clearing denominators we may assume that $t\in\mathbb{Z}^r$. Hence, by the previous paragraph, (1) fails if and only if there is a nonzero $t\in\mathbb{Z}^r$ such that $c_1^{t_1}\cdots c_r^{t_r}$ is a root of unity and $\sum_it_i(d_i-1)=0$. Replacing $t$ by a suitable multiple $mt$, this happens if and only if (2) fails.

As for condition (3), note that $f_i(z)/z=c_iz^{d_i-1}$, and so
\[\prod_{i=1}^r\Big(\frac{f_i(z)}{z}\Big)^{t_i}=\big(c_1^{t_1}\cdots c_r^{t_r}\big)\,z^{t_1(d_1-1)+\dots+t_r(d_r-1)}\]
for all $t\in\mathbb{Z}^r$. Since $z$ is transcendental over $K$, the right side equals $1$ if and only if $c_1^{t_1}\cdots c_r^{t_r}=1$ and $\sum_it_i(d_i-1)=0$. Hence (2) and (3) are equivalent.

Finally, $\sum_i\lambda_iP(f_i)=0$ if and only if $\sum_i\big(\lambda_i/(d_i-1)\big)u_i=0$. Hence, arguing as above, $P(f_1),\dots,P(f_r)$ are linearly dependent if and only if there is a nonzero $t\in\mathbb{Z}^r$ such that $c_1^{t_1}\cdots c_r^{t_r}$ is a root of unity, which happens if and only if there is a nonzero $t\in\mathbb{Z}^r$ such that $c_1^{t_1}\cdots c_r^{t_r}=1$.
\end{proof}
In light of Proposition \ref{prop:centers+indep}, we make the following definition.
\begin{defin}\label{def:rel+indep}
Let $f_1,\dots,f_r\in\Mon(K)$ with $\deg(f_i)\geq2$. If any (and hence all) of the equivalent conditions in Proposition \ref{prop:centers+indep} hold, then we say that the leading coefficients $\lc(f_1),\dots,\lc(f_r)$ are \emph{multiplicatively independent relative to the degrees} $\deg(f_1),\dots,\deg(f_r)$.
\end{defin}
\begin{rmk} In particular, if $c_1,\dots,c_r$ are multiplicatively independent, then they are multiplicatively independent relative to the degrees, and so the centers $P(f_1),\dots,P(f_r)$ are affinely independent. However, the converse is false. For example, let $K=\QQ$, $f_1=z^2$, and $f_2=2z^2$. Then $c_1=1$ and $c_2=2$ are multiplicatively dependent. On the other hand, $f_1(z)/z=z$ and $f_2(z)/z=2z$ are multiplicatively independent in $\QQ(z)^\times$, and indeed $P(f_1)=0$ and $P(f_2)=-(2\otimes1)$ are distinct points of $V(\mathcal{M})\cong\QQ$.
\end{rmk}
\subsection{Semigroups of monomials}
Combining the results in Section \ref{sec:homotheties} with those in Subsection \ref{subsec:linear+action}, we obtain several results on the semigroup structure of various semigroups of monomials.
\begin{prop}\label{prop:free+monomials} Let $K$ be a field and let $c_1z^{d_1},\dots,c_rz^{d_r}\in \Mon(K)$ be monomials over $K$ for some $r,d_1,\dots,d_r\geq2$. Moreover, assume that $c_1,\dots,c_r$ are multiplicatively independent relative to $d_1,\dots, d_r$. Then $\langle c_1z^{d_1},\dots,c_rz^{d_r}\rangle$ is a free semigroup of rank $r$.
\end{prop}
\begin{proof}
Let $f_i=c_iz^{d_i}$, let $\mathcal{M}=\langle f_1,\dots,f_r\rangle$, and let $V=V(\mathcal{M})$, which is a vector space over the ordered field $\QQ$. By part (1) of Lemma \ref{lem:monomial+action}, the map $f\mapsto A_f$ is a semigroup homomorphism from $\mathcal{M}$ onto $\mathcal{S}(\mathcal{M})=\langle A_{f_1},\dots,A_{f_r}\rangle$. Moreover, each $A_{f_i}$ is a homothety of $V$ with ratio $d_i\geq2$ and center $P(f_i)$, and the centers $P(f_1),\dots,P(f_r)$ are affinely independent by Proposition \ref{prop:centers+indep} and our assumption that $c_1,\dots,c_r$ are multiplicatively independent relative to $d_1,\dots,d_r$. Finally, since $d_i\geq2$ for all $i$, we have that $d_i^{-1}+d_j^{-1}\leq\frac{1}{2}+\frac{1}{2}=1$ for all $i\neq j$. Hence, part (1) of Theorem \ref{thm:free+homotheties} implies that $\mathcal{S}(\mathcal{M})$ is free of rank $r$ on the generators $A_{f_1},\dots,A_{f_r}$.

It remains to transfer freeness from $\mathcal{S}(\mathcal{M})$ back to $\mathcal{M}$. For a nonempty word $w=(i_1,\dots,i_k)$ in the letters $1,\dots,r$, write
\[f_w=f_{i_1}\circ\dots\circ f_{i_k}\in\mathcal{M}\qquad\text{and}\qquad A_w=A_{f_{i_1}}\circ\dots\circ A_{f_{i_k}}\in\mathcal{S}(\mathcal{M}).\]
Then applying part (1) of Lemma \ref{lem:monomial+action} repeatedly, we see that
\[A_{f_w}=A_{f_{i_1}\circ\dots\circ f_{i_k}}=A_{f_{i_1}}\circ\dots\circ A_{f_{i_k}}=A_w\]
for every nonempty word $w$. Now suppose that $w$ and $w'$ are nonempty words in the letters $1,\dots,r$ such that $f_w=f_{w'}$. Then 
\[A_w=A_{f_w}=A_{f_{w'}}=A_{w'},\]
and so $w=w'$, since $\mathcal{S}(\mathcal{M})$ is free of rank $r$ on the generators $A_{f_1},\dots,A_{f_r}$. Hence distinct nonempty words in $f_1,\dots,f_r$ give distinct elements of $\mathcal{M}$, that is, $\mathcal{M}$ is free of rank $r$ as claimed.
\end{proof}
Next, we use Theorem \ref{thm:free+products+subsemigroups} to give conditions under which a semigroup of monomials is a free product of commutative subsemigroups, which need not be cyclic.
\begin{prop}\label{prop:free+products+monomials} Let $K$ be a field, let $\mathcal{M}_1,\dots,\mathcal{M}_n\subseteq \Mon(K)$ be commutative semigroups of monomials of degree at least $2$, and let $\mathcal{M}=\langle \mathcal{M}_1\cup\dots\cup\mathcal{M}_n \rangle$. Moreover, assume that:   
\begin{enumerate}
\item[\textup{(1)}] The groups $\Gamma(\mathcal{M}_i)$ are torsion-free.\vspace{.15cm}    
\item[\textup{(2)}] The points $P_1,\dots, P_n\in V(\mathcal{M})$ are affinely independent, where $P_i$ denotes the common center of the homotheties $A_f$ with $f\in\mathcal{M}_i$. 
\vspace{.15cm} 
\item[\textup{(3)}] There is a finite set $\Sigma$ of prime numbers such that $p\mid\deg(f)$ for all $f\in\mathcal{M}$ and all $p\in\Sigma$ and such that the map 
\[\text{$\mathcal{D}(\mathcal{M}_i)\rightarrow\mathbb{Z}^{|\Sigma|}$\, given by\, $d\mapsto\big(v_p(d)\big)_{p\in\Sigma}$}\] 
is injective for $1\leq i\leq n$.  
\vspace{.15cm} 
\end{enumerate}
Then $\mathcal{M}=\mathcal{M}_1*\dots*\mathcal{M}_n$ is a free product.
\end{prop}
\begin{proof}
If $n=1$, there is nothing to prove, so we may assume that $n\geq2$. Throughout, let $V=V(\mathcal{M})$, and for $f\in\mathcal{M}$ let $A_f$ be the homothety of $V$ given in \eqref{eq:monomial+Af}, so that $\rho(A_f)=\deg(f)\geq2$. We note first that the centers $P_i$ in condition (2) are well-defined: if $f,g\in\mathcal{M}_i$, then $f\circ g=g\circ f$, so $A_f$ and $A_g$ commute, and hence they have the same center by Lemma \ref{lem:commute}. Moreover, $V\neq0$, since it contains the distinct points $P_1$ and $P_2$. In particular, the ratio $\rho(A_f)=\deg(f)$ is determined by the map $A_f$. Finally, $\Sigma\neq\varnothing$, since each $\mathcal{D}(\mathcal{M}_i)$ is an infinite subset of $\mathbb{Z}$ (it is closed under multiplication and contains integers $d\geq2$), and so it cannot inject into $\mathbb{Z}^{0}$.

Next, since each $\mathcal{M}_i$ is commutative and $\Gamma(\mathcal{M}_i)$ is torsion-free by condition (1), part (4) of Lemma \ref{lem:monomial+action} implies that $f\mapsto\deg(f)$ is injective on $\mathcal{M}_i$. In particular, $f\mapsto A_f$ is also injective on $\mathcal{M}_i$, since $\rho(A_f)=\deg(f)$.

We now apply Theorem \ref{thm:free+products+subsemigroups} with $F=\QQ$, with $\Sigma$ viewed as a set of $p$-adic places of $\QQ$, and with the semigroup $\mathcal{S}(\mathcal{M})$ and its subsemigroups
\[\mathcal{S}_i=\{A_f\,:\,f\in\mathcal{M}_i\}\qquad (1\leq i\leq n).\]
Since $\mathcal{M}$ is generated by $\mathcal{M}_1\cup\dots\cup\mathcal{M}_n$ and $f\mapsto A_f$ is a homomorphism by part (1) of Lemma \ref{lem:monomial+action}, we have $\mathcal{S}(\mathcal{M})=\langle\mathcal{S}_1\cup\dots\cup\mathcal{S}_n\rangle$. This gives condition (1) of Theorem \ref{thm:free+products+subsemigroups}, and condition (2) of Theorem \ref{thm:free+products+subsemigroups} is our assumption (2). Next, if $f\in\mathcal{M}$ and $p\in\Sigma$, then $p\mid\deg(f)$ by condition (3), and so $|\rho(A_f)|_p=|\deg(f)|_p\leq p^{-1}<1$. This gives condition (3) of Theorem \ref{thm:free+products+subsemigroups}. Finally, if $A_f,A_g\in\mathcal{S}_i$ satisfy $|\rho(A_f)|_p=|\rho(A_g)|_p$ for all $p\in\Sigma$, then $|\deg(f)|_p=|\deg(g)|_p$ for all $p\in\Sigma$. Hence $\deg(f)=\deg(g)$ by condition (3), since $|d|_p=p^{-v_p(d)}$, and so $f=g$ by the previous paragraph. In particular, $A_f=A_g$, which gives condition (4) of Theorem \ref{thm:free+products+subsemigroups}. Therefore, $\mathcal{S}(\mathcal{M})=\mathcal{S}_1*\dots*\mathcal{S}_n$.

Lastly, we lift this conclusion to $\mathcal{M}$. Suppose that $(f_1,\dots,f_k)$ and $(g_1,\dots,g_l)$ are reduced words for $\mathcal{M}_1,\dots,\mathcal{M}_n$, with $f_t\in\mathcal{M}_{i_t}$ and $g_t\in\mathcal{M}_{j_t}$, such that $f_1\circ\dots\circ f_k=g_1\circ\dots\circ g_l$. Then $(A_{f_1},\dots,A_{f_k})$ and $(A_{g_1},\dots,A_{g_l})$ are reduced words for $\mathcal{S}_1,\dots,\mathcal{S}_n$, and
\[A_{f_1}\circ\dots\circ A_{f_k}=A_{g_1}\circ\dots\circ A_{g_l}\]
by part (1) of Lemma \ref{lem:monomial+action}. Since $\mathcal{S}(\mathcal{M})=\mathcal{S}_1*\dots*\mathcal{S}_n$, we deduce that $k=l$, that $i_t=j_t$, and that $A_{f_t}=A_{g_t}$ for all $t$. But then $f_t=g_t$ for all $t$, since $f\mapsto A_f$ is injective on each $\mathcal{M}_i$. Hence, the canonical map $\mathcal{M}_1*\dots*\mathcal{M}_n\to\mathcal{M}$ is injective, and so $\mathcal{M}=\mathcal{M}_1*\dots*\mathcal{M}_n$ as claimed.
\end{proof}
We now prove Theorem \ref{thm:partially+commutative+monomials} from the introduction, which we restate here.
\begin{restatedthm}{thm:partially+commutative+monomials}\ThmFreeProductMonomialsBody\end{restatedthm}
\begin{proof} First, since every field $K$ of characteristic zero contains an isomorphic copy of the rational numbers, we have that $\Mon(\QQ)\subseteq\Mon(K)$. Hence, it suffices to prove the claim for $K=\mathbb{Q}$. 

Let $m=\max\{m_1,\dots,m_r\}$, let $a_1,\dots,a_r\in \mathbb{Q}$ be positive and multiplicatively independent rational numbers (for instance, distinct primes), and let $\Sigma=\{p_1,\dots,p_m\}$ be any set of $m$ distinct prime numbers. Moreover, for $1\leq j\leq m$, let $u_j\in\mathbb{Z}^m$ be the vector with a $2$ in the $j$-th coordinate and $1$'s everywhere else, 
\[u_j=(1,\dots,1,2,1,\dots,1),\]
and let $d_j=p_j\cdot p_1p_2\cdots p_m$, so that $\big(v_{p_1}(d_j),\dots,v_{p_m}(d_j)\big)=u_j$. Finally, set 
\[f_{ij}(z)=a_i^{d_j-1}z^{d_j}\in\Mon(\mathbb{Q})\qquad\text{for $1\leq i\leq r$ and $1\leq j\leq m_i$.}\]
Note that $f_{ij}=\lambda_i^{-1}\circ z^{d_j}\circ\lambda_i$, where $\lambda_i(z)=a_iz$. In particular, since power maps commute with one another under composition, the semigroup $\mathcal{M}_i=\langle f_{i1},\dots, f_{im_i}\rangle$ is commutative for each $1\leq i\leq r$. More explicitly, it follows from \eqref{eq:monomial+comp} that 
\begin{equation}\label{eq:Mi+explicit}
\mathcal{M}_i=\big\{a_i^{d-1}z^d\,:\,d\in\mathcal{D}(\mathcal{M}_i)\big\},\qquad\text{where}\qquad \mathcal{D}(\mathcal{M}_i)=\langle d_1,\dots,d_{m_i}\rangle
\end{equation}
is the multiplicative semigroup generated by $d_1,\dots,d_{m_i}$. We claim that $\mathcal{M}=\langle \mathcal{M}_1\cup\dots\cup\mathcal{M}_r\rangle$ has the desired structure. To see this, we first check that the conditions of Proposition \ref{prop:free+products+monomials} are met. Note that every element of $\mathcal{M}$ has degree at least $2$, since $d_j\geq2$ for all $j$.

For condition (1), note that $\Gamma(\mathcal{M}_i)\subseteq\Gamma(\mathcal{M})\subseteq\mathbb{Q}_{>0}$, since the $a_i$ are positive. But $\mathbb{Q}_{>0}$ is torsion-free, since the only roots of unity in $\QQ$ are $\pm1$. Hence each $\Gamma(\mathcal{M}_i)$ is torsion-free. 

For condition (2), let \[\Gamma'=\big\{a_1^{t_1}\cdots a_r^{t_r}\,:\,t_1,\dots,t_r\in\mathbb{Z}\big\}\subseteq\QQ^\times\] be the subgroup generated by $a_1,\dots,a_r$, which is a free abelian group with basis $a_1,\dots,a_r$, since the $a_i$ are multiplicatively independent. Then $\Gamma(\mathcal{M})\subseteq\Gamma'$ by \eqref{eq:Mi+explicit}, and since $\QQ$ is flat over $\mathbb{Z}$, this inclusion induces an injective linear map $V(\mathcal{M})\hookrightarrow\Gamma'\otimes_{\mathbb{Z}}\QQ$. We use this map to view $V(\mathcal{M})$ as a subspace of $\Gamma'\otimes_{\mathbb{Z}}\QQ\cong\QQ^r$. Now if $f=a_i^{d-1}z^d\in\mathcal{M}_i$, then \eqref{eq:monomial+center} implies that 
\[P(f)=-\frac{1}{d-1}\big(a_i^{d-1}\otimes1\big)=-\frac{d-1}{d-1}\big(a_i\otimes 1\big)=-(a_i\otimes1).\]
Hence the common center of the homotheties $A_f$ with $f\in\mathcal{M}_i$ is $P_i=-(a_i\otimes1)$. But $a_1\otimes1,\dots,a_r\otimes1$ form a basis of $\Gamma'\otimes_{\mathbb{Z}}\QQ$, and so $P_1,\dots,P_r$ are linearly independent, and hence also affinely independent.

For condition (3), note that $p_k\mid d_j$ for all $1\leq j,k\leq m$. Hence $p_k\mid\deg(f)$ for all $f\in\mathcal{M}$ and all $p_k\in\Sigma$, since every such degree is a product of the $d_j$. Moreover, every $d\in\mathcal{D}(\mathcal{M})$ is a product of primes in $\Sigma$, and so, by unique factorization, $d$ is determined by the vector $\big(v_{p_1}(d),\dots,v_{p_m}(d)\big)$. In particular, the map $\mathcal{D}(\mathcal{M}_i)\rightarrow\mathbb{Z}^{m}$ given by $d\mapsto\big(v_{p_1}(d),\dots,v_{p_m}(d)\big)$ is injective for all $1\leq i\leq r$. 

Therefore, Proposition \ref{prop:free+products+monomials} implies that $\mathcal{M}=\mathcal{M}_1*\dots*\mathcal{M}_r$. It remains to show that $\mathcal{M}_i\cong\mathcal{A}(m_i)$ for each $i$. Since $\mathcal{M}_i$ is commutative and $\Gamma(\mathcal{M}_i)$ is torsion-free, part (4) of Lemma \ref{lem:monomial+action} implies that $\mathcal{M}_i\cong\mathcal{D}(\mathcal{M}_i)$; this also follows directly from \eqref{eq:Mi+explicit}. Moreover, the map $\mathbb{Z}_{\geq0}^{m_i}\setminus\{0\}\to\mathcal{D}(\mathcal{M}_i)$ given by $(t_1,\dots,t_{m_i})\mapsto d_1^{t_1}\cdots d_{m_i}^{t_{m_i}}$ is a surjective homomorphism, and composing it with the injective map in the previous paragraph gives $(t_1,\dots,t_{m_i})\mapsto t_1u_1+\dots+t_{m_i}u_{m_i}$. But the vectors $u_1,\dots,u_m$ are linearly independent over $\mathbb{Q}$; to see this, one may check that the determinant of the $m\times m$ matrix with rows $u_1,\dots,u_m$, i.e., the matrix with $2$'s down the main diagonal and $1$'s everywhere else, is equal to $m+1\neq0$. In particular, since $m_i\leq m$, the vectors $u_1,\dots,u_{m_i}$ are also linearly independent, and so the map $(t_1,\dots,t_{m_i})\mapsto d_1^{t_1}\cdots d_{m_i}^{t_{m_i}}$ is injective. Therefore $\mathcal{D}(\mathcal{M}_i)\cong\mathcal{A}(m_i)$, and so $\mathcal{M}_i\cong\mathcal{A}(m_i)$ for all $1\leq i\leq r$. Hence $\mathcal{M}=\mathcal{M}_1*\dots*\mathcal{M}_r\cong\mathcal{A}(m_1)*\dots*\mathcal{A}(m_r)$, as claimed.   
\end{proof}
\section{Polynomials}\label{sec:polynomials}
\subsection{Leading terms}\label{subsec:leading+terms}
Let $K$ be a field. For a nonconstant polynomial $f\in K[z]$, we write $\lc(f)$ and $\deg(f)$ for its leading coefficient and degree, respectively, and we call the monomial
\[\lt(f):=\lc(f)z^{\deg(f)}\in\Mon(K)\]
the \emph{leading term} of $f$. Now let $f,g\in K[z]$ be nonconstant, and write $f(z)=\sum_{k=0}^{d}a_kz^k$ with $d=\deg(f)$. Then $f\circ g=\sum_{k=0}^da_kg^k$, and the term $a_dg^d$ has degree $d\deg(g)$ and leading coefficient $a_d\lc(g)^d\neq0$, whereas the terms $a_kg^k$ with $k<d$ have strictly smaller degree. Hence $\lc(f\circ g)=\lc(f)\lc(g)^{\deg(f)}$ and $\deg(f\circ g)=\deg(f)\deg(g)$, and so \eqref{eq:monomial+comp} implies that
\begin{equation}\label{eq:lt+hom}
\lt(f\circ g)=\lt(f)\circ\lt(g).
\end{equation}
In particular, if $\mathcal{S}\subseteq K[z]$ is a semigroup of nonconstant polynomials under composition, then $\lt(\mathcal{S}):=\{\lt(f)\,:\,f\in\mathcal{S}\}$ is a semigroup of monomials, and the \emph{leading term map}
\[\lt\colon\mathcal{S}\longrightarrow\lt(\mathcal{S}),\qquad f\longmapsto\lt(f),\]
is a surjective semigroup homomorphism. Moreover, we note that if the semigroup $\mathcal{S}$ is generated by $f_1,\dots,f_r$, then $\lt(\mathcal{S})$ is generated by $\lt(f_1),\dots,\lt(f_r)$.

In general, the leading term map is not injective; for instance, $z^2$ and $z^2+1$ have the same leading term. However, when $\lt\colon\mathcal{S}\to\lt(\mathcal{S})$ is injective, and hence an isomorphism, we may transfer the structure of the semigroup of monomials $\lt(\mathcal{S})$, studied in Section \ref{sec:monomials}, directly to $\mathcal{S}$. For example, if $\lt(\mathcal{S})$ is free, or is a free product of commutative subsemigroups $\lt(\mathcal{S}_i)$, then the same is true of $\mathcal{S}$. Moreover, the injectivity of the leading term map is also a key input in our results on orbits below. Roughly speaking, at points of large absolute value, a polynomial $f$ behaves like its leading term $\lt(f)$. Hence, when $\lt$ is injective, distinct elements of $\mathcal{S}$ can often be distinguished by their values at a single point, so that the evaluation map $f\mapsto f(P)$ is injective; see Theorem \ref{thm:strongly-wandering}. This, in turn, allows us to count points in orbits by counting elements of $\mathcal{S}$; see Theorem \ref{thm:ht+count+poly}.

The following result gives a simple criterion, in terms of the leading coefficients and degrees of the generators, which ensures both that $\mathcal{S}$ is free and that the leading term map is an isomorphism.
\begin{thm}\label{thm:lt+free}
Let $K$ be a field, let $f_1,\dots,f_r\in K[z]$ be polynomials of degree at least $2$, and let $\mathcal{S}=\langle f_1,\dots,f_r\rangle$. Moreover, write $c_i=\lc(f_i)$ and $d_i=\deg(f_i)$, and assume that $c_1,\dots,c_r$ are multiplicatively independent relative to $d_1,\dots,d_r$. Then $\mathcal{S}$ is a free semigroup of rank $r$. Moreover, the leading term map $\lt\colon\mathcal{S}\to\lt(\mathcal{S})$ is an isomorphism.
\end{thm}
\begin{proof}
By \eqref{eq:lt+hom}, the semigroup $\lt(\mathcal{S})=\langle c_1z^{d_1},\dots,c_rz^{d_r}\rangle$ is generated by the leading terms of the $f_i$. If $r\geq2$, then $\lt(\mathcal{S})$ is free of rank $r$ by Proposition \ref{prop:free+monomials}. On the other hand, if $r=1$, then $\lt(\mathcal{S})$ is also free of rank $1$, since the powers $(c_1z^{d_1})^{\circ k}$ have distinct degrees $d_1^k$.

For a nonempty word $w=(i_1,\dots,i_k)$ in the letters $1,\dots,r$, write $f_w=f_{i_1}\circ\dots\circ f_{i_k}$ and $\lt(f)_w=\lt(f_{i_1})\circ\dots\circ\lt(f_{i_k})$. Then \eqref{eq:lt+hom} implies that $\lt(f_w)=\lt(f)_w$ for all $w$. Now suppose that $f_w$ and $f_{w'}$ are elements of $\mathcal{S}$ with $\lt(f_w)=\lt(f_{w'})$. Then $\lt(f)_w=\lt(f)_{w'}$, and so $w=w'$ since $\lt(\mathcal{S})$ is free of rank $r$. In particular, $f_w=f_{w'}$. Since every element of $\mathcal{S}$ is of the form $f_w$, this shows that the leading term map is injective, and hence an isomorphism. Moreover, the argument also shows that $f_w=f_{w'}$ implies $w=w'$, so that $\mathcal{S}$ is free of rank $r$.
\end{proof}

Next, we use leading terms to produce semigroups of polynomials that are free products of commutative subsemigroups. The key point is that, in characteristic zero, commuting polynomials are determined by their leading terms.
\begin{lem}\label{lem:commuting+lt}
Let $K$ be a field of characteristic zero, and let $f,g\in K[z]$ be polynomials of degree at least $2$ such that $f\circ g=g\circ f$ and $\lt(f)=\lt(g)$. Then $f=g$.
\end{lem}
\begin{proof}
Let $d=\deg(f)=\deg(g)$, and suppose for a contradiction that $h=g-f\neq0$. Then $e=\deg(h)<d$, since $\lt(f)=\lt(g)$. On one hand, $g\circ f-f\circ f=h\circ f$ has degree $ed$. On the other hand, Taylor's formula gives
\[f\circ g-f\circ f=f(f+h)-f(f)=\sum_{k=1}^d\frac{f^{(k)}(f)}{k!}\,h^k.\]
The $k$-th term has degree $d(d-k)+ke=d(d-1)+e-(k-1)(d-e)$, which is largest when $k=1$. Moreover, the leading coefficient of the term with $k=1$ is $d\lc(f)^d\lc(h)\neq0$, since $K$ has characteristic zero. Hence $f\circ g-f\circ f$ has degree $d(d-1)+e$. But $f\circ g=g\circ f$, so that $d(d-1)+e=ed$, that is, $(d-1)(d-e)=0$. This contradicts $d\geq2$ and $e<d$. Therefore $f=g$.
\end{proof}
With Lemma \ref{lem:commuting+lt} in place, we can extend Proposition \ref{prop:free+products+monomials} from semigroups of monomials to semigroups of polynomials that are not necessarily monomials.
\begin{thm}\label{thm:lt+free+product}
Let $K$ be a field of characteristic zero, let $\mathcal{S}_1,\dots,\mathcal{S}_n\subseteq K[z]$ be commutative semigroups of polynomials of degree at least $2$, and let $\mathcal{S}=\langle\mathcal{S}_1\cup\dots\cup\mathcal{S}_n\rangle$. Moreover, assume that the semigroups of monomials $\lt(\mathcal{S}_1),\dots,\lt(\mathcal{S}_n)$ satisfy conditions \textup{(1)}--\textup{(3)} of Proposition \ref{prop:free+products+monomials}. Then $\mathcal{S}=\mathcal{S}_1*\dots*\mathcal{S}_n$, and the leading term map $\lt\colon\mathcal{S}\to\lt(\mathcal{S})$ is an isomorphism. In particular, $\mathcal{S}_i\cong\lt(\mathcal{S}_i)$ for all $1\leq i\leq n$.
\end{thm}
\begin{proof}
Each $\lt(\mathcal{S}_i)$ is a commutative semigroup of monomials of degree at least $2$, being the image of $\mathcal{S}_i$ under the homomorphism $\lt$, and $\lt(\mathcal{S})$ is generated by $\lt(\mathcal{S}_1)\cup\dots\cup\lt(\mathcal{S}_n)$. Hence Proposition \ref{prop:free+products+monomials} implies that $\lt(\mathcal{S})=\lt(\mathcal{S}_1)*\dots*\lt(\mathcal{S}_n)$. Moreover, since each $\mathcal{S}_i$ is commutative, Lemma \ref{lem:commuting+lt} implies that the leading term map is injective on each $\mathcal{S}_i$.

Now note that every element of $\mathcal{S}$ is the product of some reduced word for $\mathcal{S}_1,\dots,\mathcal{S}_n$, since adjacent letters in the same factor may be merged. Suppose that $(s_1,\dots,s_k)$ and $(s_1',\dots,s_l')$ are reduced words for $\mathcal{S}_1,\dots,\mathcal{S}_n$, with $s_t\in\mathcal{S}_{i_t}$ and $s_t'\in\mathcal{S}_{j_t}$, such that
\[\lt(s_1\circ\dots\circ s_k)=\lt(s_1'\circ\dots\circ s_l').\]
Then, by \eqref{eq:lt+hom}, the words $(\lt(s_1),\dots,\lt(s_k))$ and $(\lt(s_1'),\dots,\lt(s_l'))$ are reduced words for the semigroups $\lt(\mathcal{S}_1),\dots,\lt(\mathcal{S}_n)$ with the same product in $\lt(\mathcal{S})$. Since $\lt(\mathcal{S})$ is the free product of $\lt(\mathcal{S}_1),\dots,\lt(\mathcal{S}_n)$, we deduce that $k=l$, that $i_t=j_t$, and that $\lt(s_t)=\lt(s_t')$ for all $t$. Hence $s_t=s_t'$ for all $t$, since $\lt$ is injective on each $\mathcal{S}_i$. This shows that $\lt$ is injective on $\mathcal{S}$. Moreover, applying the same argument to reduced words with the same product in $\mathcal{S}$ shows that the canonical map $\mathcal{S}_1*\dots*\mathcal{S}_n\to\mathcal{S}$ is injective, and so $\mathcal{S}=\mathcal{S}_1*\dots*\mathcal{S}_n$.
\end{proof}
\begin{example}\label{ex:conjugate+powers}
Let $r,m_1,\dots,m_r\geq1$, and let $a_1,\dots,a_r$, $d_1,\dots,d_m$, and $\mathcal{M}_1,\dots,\mathcal{M}_r$ be as in the proof of Theorem \ref{thm:partially+commutative+monomials}. Moreover, let $b_1,\dots,b_r\in\QQ$ be arbitrary, let $\lambda_i(z)=a_iz+b_i$, and set
\[g_{ij}=\lambda_i^{-1}\circ z^{d_j}\circ\lambda_i\in\QQ[z]\qquad\text{for $1\leq i\leq r$ and $1\leq j\leq m_i$.}\]
Then $\lt(g_{ij})=a_i^{d_j-1}z^{d_j}$, and so $\lt(\mathcal{S}_i)=\mathcal{M}_i$ for $\mathcal{S}_i=\langle g_{i1},\dots,g_{im_i}\rangle$. Moreover, each $\mathcal{S}_i$ is commutative, since power maps commute with one another. Hence, the proof of Theorem \ref{thm:partially+commutative+monomials} and Theorem \ref{thm:lt+free+product} together imply that
\[\mathcal{S}=\langle g_{ij}\,:\,1\leq i\leq r,\; 1\leq j\leq m_i\rangle\cong\mathcal{A}(m_1)*\dots*\mathcal{A}(m_r),\]
and that the leading term map on $\mathcal{S}$ is an isomorphism. Note that the $g_{ij}$ are not monomials when $b_i\neq0$. Moreover, we stress that each factor $\mathcal{S}_i$ is conjugated by its own change of variables $\lambda_i$. In particular, if the $b_i/a_i$ are distinct, then the $g_{ij}$ do not all share a common finite totally invariant point, and so $\mathcal{S}$ is not conjugate to a semigroup of monomials.
\end{example}
\begin{rmk}\label{rmk:conjugate+powers+wandering}
For the semigroup $\mathcal{S}$ in Example \ref{ex:conjugate+powers}, we have $\Gamma(\mathcal{S})\subseteq\QQ_{>0}$, since the $a_i$ are positive, and so $\Gamma(\mathcal{S})\cap\mathbb{Z}^\times=\{1\}$. Hence, Theorem \ref{thm:strongly-wandering} below implies that every $\mathcal{S}$-escape point (see Definition \ref{def:escape+point}) is strongly $\mathcal{S}$-wandering. In particular, for such points $P$, the orbit $\Orb_{\mathcal{S}}(P)$ is in bijection with the partially commutative semigroup $\mathcal{A}(m_1)*\dots*\mathcal{A}(m_r)$; compare to \cite{Hindes2026PartiallyCommutative}.
\end{rmk}
\subsection{Strongly wandering points}

We begin with the main property of points that we study in this section. 
\begin{defin}\label{def:strongly+wandering}
Let $K$ be a field and let $\mathcal{S}\subseteq K[z]$ be a semigroup of polynomials under composition. A point $P\in K$ is called \emph{strongly $\mathcal{S}$-wandering} if the evaluation map 
\[\mathcal{S}\longrightarrow K,\qquad f\longmapsto f(P),\]
is injective; that is, if $f(P)\neq g(P)$ for all distinct $f,g\in\mathcal{S}$.
\end{defin}

Our main tool for producing strongly wandering points is the following escape lemma, which makes precise the idea that, at points of large absolute value, a polynomial behaves like its leading term. Below, for a polynomial $f(z)=\sum_{k=0}^da_kz^k$ of degree $d$ we write $a_k(f)=a_k$ for its coefficients, so that $a_d(f)=\lc(f)$.
\begin{lem}[Escape lemma]\label{lem:escape}
Let $K$ be a field with a non-archimedean absolute value $|\cdot|_v$, let $f_1,\dots,f_r\in K[z]$ be polynomials of degree at least $2$, and let $\mathcal{S}=\langle f_1,\dots,f_r\rangle$. Moreover, write $c_i=\lc(f_i)$ and $d_i=\deg(f_i)$, and set
\[R_v=R_v(f_1,\dots,f_r):=\max_{1\leq i\leq r}\,\max\bigg\{|c_i|_v^{-1/(d_i-1)},\;\max_{0\leq k<d_i}\Big(\frac{|a_k(f_i)|_v}{|c_i|_v}\Big)^{1/(d_i-k)}\bigg\}.\]
If $P\in K$ satisfies $|P|_v>R_v$, then
\[|F(P)|_v=|\lc(F)|_v\cdot|P|_v^{\deg(F)}\qquad\text{and}\qquad |F(P)|_v>R_v\]
for all $F\in\mathcal{S}$.
\end{lem}
\begin{proof}
We first consider a single generator. Let $Q\in K$ with $|Q|_v>R_v$, and fix $1\leq i\leq r$. Then for $0\leq k<d_i$, the definition of $R_v$ implies that
\[|a_k(f_i)Q^k|_v\leq|c_i|_vR_v^{d_i-k}|Q|_v^k<|c_i|_v|Q|_v^{d_i}=|c_iQ^{d_i}|_v.\]
Hence, the leading term $c_iQ^{d_i}$ is strictly larger in absolute value than every other term of $f_i(Q)$, and so the ultrametric inequality, which is an equality when the terms have distinct absolute values, implies that $|f_i(Q)|_v=|c_i|_v|Q|_v^{d_i}$. Moreover, since $|Q|_v>R_v\geq|c_i|_v^{-1/(d_i-1)}$, we have that $|c_i|_v|Q|_v^{d_i-1}>1$, and so $|f_i(Q)|_v>|Q|_v>R_v$.

We now prove the claim for $F\in\mathcal{S}$ by induction on the length of a word representing $F$. The case of length one is the previous paragraph. Otherwise, $F=f_i\circ G$ for some $1\leq i\leq r$ and some $G\in\mathcal{S}$ represented by a shorter word. By induction, $|G(P)|_v=|\lc(G)|_v|P|_v^{\deg(G)}$ and $|G(P)|_v>R_v$. Hence, the previous paragraph applied to $Q=G(P)$ implies that $|F(P)|_v=|f_i(G(P))|_v>R_v$ and that
\[|F(P)|_v=|c_i|_v|G(P)|_v^{d_i}=|c_i|_v|\lc(G)|_v^{d_i}|P|_v^{d_i\deg(G)}=|\lc(F)|_v|P|_v^{\deg(F)};\]
here we use that $\lc(f_i\circ G)=c_i\lc(G)^{d_i}$ and $\deg(f_i\circ G)=d_i\deg(G)$.
\end{proof}
\begin{rmk}\label{rmk:Rv} Note that $R_v\geq1$ whenever $|c_i|_v=1$ for some $i$. Moreover, if all of the coefficients of $f_1,\dots,f_r$ have absolute value at most $1$ and $|c_i|_v=1$ for all $i$, then $R_v=1$. In particular, if $K$ is a number field, then $R_v=1$ for all but finitely many places $v$ of $K$.
\end{rmk}

For the rest of this section, let $K$ be a number field, let $\mathfrak{o}_K$ denote its ring of integers, and let $\mathfrak{o}_K^{\times}$ denote the group of units of $\mathfrak{o}_K$. Moreover, let $M_K^0$ denote the set of non-archimedean places of $K$, and for each $v\in M_K^0$ fix an absolute value $|\cdot|_v$ on $K$ representing $v$. Given a semigroup $\mathcal{S}\subseteq K[z]$ of polynomials of degree at least $2$, we let $\Gamma(\mathcal{S})\subseteq K^\times$ denote the subgroup generated by the leading coefficients of the elements of $\mathcal{S}$. Note that if $\mathcal{S}=\langle f_1,\dots,f_r\rangle$, then $\Gamma(\mathcal{S})$ is generated by $\lc(f_1),\dots,\lc(f_r)$, since $\lc(f\circ g)=\lc(f)\lc(g)^{\deg(f)}$ for all $f,g\in\mathcal{S}$. In particular, $\Gamma(\mathcal{S})$ is a finitely generated abelian group.
\begin{defin}\label{def:Sigma}
Let $\mathcal{S}\subseteq K[z]$ be a finitely generated semigroup of polynomials of degree at least $2$. We let
\[\Sigma(\mathcal{S}):=\big\{v\in M_K^0\,:\,|c|_v\neq1\;\text{for some $c\in\Gamma(\mathcal{S})$}\big\}\]
be the set of non-archimedean places at which some leading coefficient of an element of $\mathcal{S}$ is not a $v$-adic unit.
\end{defin}
Note that $\Sigma(\mathcal{S})$ is finite, since $\Gamma(\mathcal{S})$ is finitely generated and each $c\in K^\times$ satisfies $|c|_v=1$ for all but finitely many $v$. Moreover, by definition, $|\lc(F)|_v=1$ for all $F\in\mathcal{S}$ and all $v\in M_K^0\setminus\Sigma(\mathcal{S})$.

Over number fields, when the group $\Gamma(\mathcal{S})$ contains no units other than $1$ and when the leading term map is injective, we can construct many strongly wandering points.
\medskip
\begin{thm}\label{thm:strongly-wandering} Let $K$ be a number field, and let $\mathcal{S}=\langle f_1,\dots,f_r\rangle$ for some $f_i\in K[z]$ of degree at least $2$. Moreover, assume that
\vspace{.1cm}
\begin{enumerate}
    \item[\textup{(1)}] $\Gamma(\mathcal{S})\cap \mathfrak{o}_K^{\times}=\{1\}$,\vspace{.2cm}
    \item[\textup{(2)}] the map $\mathcal{S}\rightarrow\lt{(\mathcal{S})}$ is injective.
    \vspace{.1cm}
\end{enumerate}
If $P\in K$ is such that there exists $w\in M_K^0\setminus\Sigma(\mathcal{S})$ such that $|P|_v>R_v$ for all $v\in\Sigma(\mathcal{S})\cup\{w\}$, where $R_v=R_v(f_1,\dots,f_r)$ is as in Lemma \ref{lem:escape}, then $P$ is a strongly $\mathcal{S}$-wandering point.
\end{thm}
\begin{proof} Suppose that $\mathcal{S}$, $P$, and $w$ are as above and that $F,G\in\mathcal{S}$ are such that $F(P)=G(P)$, and write $c_F=\lc(F)$ and $c_G=\lc(G)$. Then, our assumption that $|P|_v>R_v$ for all $v\in\Sigma(\mathcal{S})\cup\{w\}$ and Lemma \ref{lem:escape} imply that
\begin{equation}\label{eq:escape1}
|c_F|_v\cdot |P|_v^{\deg(F)}=|F(P)|_v=|G(P)|_v=|c_G|_v\cdot |P|_v^{\deg(G)}
\end{equation}
for all $v\in\Sigma(\mathcal{S})\cup\{w\}$. In particular, \eqref{eq:escape1} applied to the place $v=w$ and the fact that $w\not\in\Sigma(\mathcal{S})$, so that $|c_F|_w=1=|c_G|_w$, together imply that $|P|_w^{\deg(F)}=|P|_w^{\deg(G)}$. But $|P|_w>R_w\geq1$ by assumption and Remark \ref{rmk:Rv}, so we deduce that $\deg(F)=\deg(G)$. Then \eqref{eq:escape1} implies that $|c_F|_v=|c_G|_v$ for all $v\in\Sigma(\mathcal{S})$. However, $|c_F|_v=1=|c_G|_v$ for all $v\in M_K^0\setminus\Sigma(\mathcal{S})$ by definition of $\Sigma(\mathcal{S})$. Therefore, $|c_F/c_G|_v=1$ for all non-archimedean places $v$ of $K$, and so $c_F/c_G\in \Gamma(\mathcal{S})\cap \mathfrak{o}_K^{\times}=\{1\}$. Hence $c_F=c_G$. But then $\lt{(F)}=\lt{(G)}$, which implies that $F=G$ by our assumption that the map $\mathcal{S}\rightarrow\lt{(\mathcal{S})}$ is injective. The claim follows.\end{proof}
In light of the previous result, we make the following definition.
\begin{defin}\label{def:escape+point} Let $\mathcal{S}=\langle f_1,\dots,f_r\rangle$ for some $f_i\in K[z]$ of degree at least $2$. If $P\in K$ is such that there exists $w\in M_K^0\setminus\Sigma(\mathcal{S})$ such that $|P|_v>R_v(f_1,\dots,f_r)$ for all $v\in\Sigma(\mathcal{S})\cup\{w\}$, then we call $P$ an $\mathcal{S}$-escape point.
\end{defin}
Note that, although the set of places $\Sigma(\mathcal{S})$ depends only on the semigroup $\mathcal{S}$, the constants $R_v=R_v(f_1,\dots,f_r)$ depend on the chosen generators $f_1,\dots,f_r$. Hence, the notion of an $\mathcal{S}$-escape point depends on the generating set, and not just on the semigroup $\mathcal{S}$.
\begin{rmk}\label{rmk:many+escape} Note that if $f_1,\dots,f_r\in K[z]$ are any polynomials all of degree at least $2$ and $\mathcal{S}=\langle f_1,\dots,f_r\rangle$, then there exist infinitely many $\mathcal{S}$-escape points in $K$. Indeed, since $\Sigma(\mathcal{S})$ is finite, we may choose some $w\in M_K^0\setminus\Sigma(\mathcal{S})$. Let $T=\Sigma(\mathcal{S})\cup\{w\}$, and let $m\geq2$ be the product of the rational primes lying below the places in $T$. Then $|m|_v<1$ for all $v\in T$, and so $P_N=m^{-N}$ satisfies $|P_N|_v=|m|_v^{-N}>R_v$ for all $v\in T$ and all sufficiently large $N$. Moreover, the points $P_N$ are distinct, since $m\geq2$.
\end{rmk}
Moreover, if we can separate the leading coefficients of the generators of $\mathcal{S}$ using valuations, then we may produce many strongly wandering points.  
\begin{cor}\label{cor:prime+separation} Let $K$ be a number field and let $\mathcal{S}=\langle f_1,\dots,f_r\rangle$ for some $f_i\in K[z]$ of degree at least $2$. Moreover, assume that for each $1\leq i\leq r$ there exists a non-archimedean place $v_i$ of $K$ such that $v_i(\lc{(f_i)})\neq0$ and $v_i(\lc{(f_j)})=0$ for all $j\neq i$; here we also write $v_i$ for the corresponding normalized valuation on $K$. Then every $\mathcal{S}$-escape point $P\in K$ is a strongly $\mathcal{S}$-wandering point.     \end{cor}
\begin{proof} Let $c_i=\lc{(f_i)}$, let $v_i$ be valuations on $K$ as above, and suppose that $t_1,\dots,t_r\in\mathbb{Z}$ are such that $c_1^{t_1}\cdots c_r^{t_r}=u$ for some unit $u\in\mathfrak{o}_K^{\times}$ (including the case when $u=1$).  Then applying the valuation $v_i$ we see that
\[t_iv_i(c_i)=t_1v_i(c_1)+\dots+t_rv_i(c_r)=v_i(c_1^{t_1}\cdots c_r^{t_r})=v_i(u)=0,\]
since $v_i(c_j)=0$ for all $j\neq i$. In particular, $t_i=0$ as $v_i(c_i)$ is assumed to be nonzero. Repeating this argument, we see that $t_i=0$ for all $1\leq i\leq r$. Hence, condition (1) of Theorem \ref{thm:strongly-wandering} holds. Likewise, $c_1,\dots,c_r$ are multiplicatively independent, and hence multiplicatively independent relative to the degrees, so that Theorem \ref{thm:lt+free} implies that $\mathcal{S}=\langle f_1,\dots,f_r \rangle$ is free of rank $r$ and the map $\mathcal{S}\rightarrow\lt{(\mathcal{S})}$ is injective. Thus, condition (2) of Theorem \ref{thm:strongly-wandering} holds also. In particular, if $P\in K$ is an $\mathcal{S}$-escape point, then $P$ is a strongly $\mathcal{S}$-wandering point by Theorem \ref{thm:strongly-wandering}.     
\end{proof}
\section{Applications}
Under the hypotheses of Theorem \ref{thm:strongly-wandering}, the evaluation map $F\mapsto F(P)$ is a bijection from $\mathcal{S}$ onto $\Orb_{\mathcal{S}}(P)$ for every $\mathcal{S}$-escape point $P$. Hence, we can deduce asymptotics for the number of points of bounded height in such orbits from earlier work on counting functions; see, for instance, \cite{MR4988033,MR4449715,Hindes2026PartiallyCommutative}. 
\begin{thm}\label{thm:ht+count+poly} Let $K$ be a number field, let $r\geq2$, and let $\mathcal{S}=\langle f_1,\dots,f_r\rangle$ for some $f_i\in K[z]$ of degree at least $2$. Moreover, assume that
\vspace{.1cm} 
\begin{enumerate}
    \item[\textup{(1)}] $\Gamma(\mathcal{S})\cap \mathfrak{o}_K^{\times}=\{1\}$,\vspace{.2cm}   
    \item[\textup{(2)}] $\rank(\Gamma(\mathcal{S}))=r$. 
    \vspace{.1cm} 
\end{enumerate}
Then for all $\mathcal{S}$-escape points $P\in K$, we have that  
\[\#\{Q\in\Orb_{\mathcal{S}}(P)\,:\,h(Q)\leq x\}\asymp x^{\alpha},\]
where $\alpha>0$ is the unique solution to $\sum_{i=1}^r\deg(f_i)^{-\alpha}=1$. Moreover, if in addition the degrees $\deg(f_1),\dots,\deg(f_r)$ are not all powers of a single integer, then
\[\#\{Q\in\Orb_{\mathcal{S}}(P)\,:\,h(Q)\leq x\}\sim c(P)x^{\alpha}\]
for some constant $c(P)>0$ depending on $P$. 
\end{thm}
\begin{proof} We note first that $\Gamma(\mathcal{S})$ is generated by $c_i=\lc(f_i)$ for $1\leq i\leq r$. Hence, condition (2) implies that $c_1,\dots,c_r$ are multiplicatively independent, and thus also multiplicatively independent relative to $\deg(f_1),\dots,\deg(f_r)$. Therefore, Theorem \ref{thm:lt+free} implies that $\mathcal{S}$ is free of rank $r$ and that the map $\mathcal{S}\rightarrow\lt{(\mathcal{S})}$ is injective. Hence, Theorem \ref{thm:strongly-wandering} implies that escape points are strongly wandering. In particular, if $P$ is such a point, then the map $F\mapsto F(P)$ is injective, so that 
\[\#\{Q\in\Orb_{\mathcal{S}}(P)\,:\, h(Q)\leq x\}=\#\{F\in \mathcal{S}\,:\, h(F(P))\leq x\}.\]
Likewise, $P$ is not preperiodic in the sense of \cite[Definition 1.1]{MR4988033}: if $g\circ F(P)=F(P)$ for some $F,g\in\mathcal{S}$, then $g\circ F=F$ by injectivity, which is impossible since $\deg(g\circ F)>\deg(F)$. Now view each $f_i$ as an endomorphism of $\mathbb{P}^1$ of degree $\deg(f_i)\geq2$, so that $\{f_1,\dots,f_r\}$ is polarized by $\mathcal{O}(1)$ and the associated height on $K\subseteq\mathbb{P}^1(K)$ is $h$. Therefore, the desired asymptotics follow from statements (3) and (4) of \cite[Theorem 1.2]{MR4988033}, respectively. 
\end{proof}
\begin{rmk}\label{rmk:separated+ht} The height asymptotics in Theorem \ref{thm:ht+count+poly} hold for all $\mathcal{S}$-escape points in $K$ whenever the leading coefficients of the generators of $\mathcal{S}$ can be separated by valuations (in the sense of Corollary \ref{cor:prime+separation}).  
\end{rmk}
Likewise, we can deduce results on the size of orbits modulo primes from \cite{MR4662644}. To state the results we fix some notation. As above, let $K$ be a number field with ring of integers $\mathfrak{o}_K$. By a \emph{prime} of $K$ we mean a nonzero prime ideal $\mathfrak{p}\subseteq\mathfrak{o}_K$. For such a prime, we write $k_{\mathfrak{p}}=\mathfrak{o}_K/\mathfrak{p}$ for its residue field, $\N\mathfrak{p}=\#k_{\mathfrak{p}}$ for its norm, and $\mathfrak{o}_{\mathfrak{p}}=\{x\in K\,:\,v_{\mathfrak{p}}(x)\geq0\}$ for the local ring of $K$ at $\mathfrak{p}$. Moreover, we write $x\mapsto\tilde{x}$ for the reduction map $\mathfrak{o}_{\mathfrak{p}}\to k_{\mathfrak{p}}$, which is a surjective ring homomorphism.
\begin{defin}\label{def:good+reduction}
Let $\mathfrak{p}$ be a prime of $K$. We say that a polynomial $f\in K[z]$ has \emph{good reduction} at $\mathfrak{p}$ if all of the coefficients of $f$ lie in $\mathfrak{o}_{\mathfrak{p}}$ and $\lc(f)\in\mathfrak{o}_{\mathfrak{p}}^{\times}$. In this case, we write $\tilde{f}\in k_{\mathfrak{p}}[z]$ for the polynomial obtained by reducing the coefficients of $f$ modulo $\mathfrak{p}$, so that $\deg(\tilde{f})=\deg(f)$.
\end{defin}
Note that if $f,g\in K[z]$ have good reduction at $\mathfrak{p}$, then so does $f\circ g$, and $\widetilde{f\circ g}=\tilde{f}\circ\tilde{g}$. Indeed, the coefficients of $f\circ g$ are polynomial expressions with integer coefficients in the coefficients of $f$ and $g$, and $\lc(f\circ g)=\lc(f)\lc(g)^{\deg(f)}$ is a unit in $\mathfrak{o}_{\mathfrak{p}}$. Likewise, $\widetilde{f(P)}=\tilde{f}(\tilde{P})$ for all $P\in\mathfrak{o}_{\mathfrak{p}}$. Hence, if the generators of $\mathcal{S}=\langle f_1,\dots,f_r\rangle$ all have good reduction at $\mathfrak{p}$, then so does every $F\in\mathcal{S}$, and the reduction of $\mathcal{S}$ modulo $\mathfrak{p}$ is the semigroup 
\[\tilde{\mathcal{S}}=\{\tilde{F}\,:\,F\in\mathcal{S}\}=\langle\tilde{f}_1,\dots,\tilde{f}_r\rangle\subseteq k_{\mathfrak{p}}[z].\] 
Moreover, since a given polynomial has only finitely many coefficients, $f_1,\dots,f_r$ all have good reduction at all but finitely many primes of $K$.
\begin{rmk}\label{rmk:good+reduction} Definition \ref{def:good+reduction} agrees with the usual notion of good reduction for $f$, viewed as an endomorphism of $\mathbb{P}^1$ of degree $d=\deg(f)$. To see this, note that $f$ is given in homogeneous coordinates by $[X:Y]\mapsto[F(X,Y):Y^d]$, where $F(X,Y)=Y^df(X/Y)$, and that the resultant of $F$ and $Y^d$ is $\pm\lc(f)^d$.
\end{rmk}

Next, we define the size of an orbit modulo a prime.
\begin{defin}\label{def:m_p}
Let $\mathcal{S}=\langle f_1,\dots,f_r\rangle$ for some $f_i\in K[z]$, let $P\in K$, and let $\mathfrak{p}$ be a prime of $K$. If $f_1,\dots,f_r$ all have good reduction at $\mathfrak{p}$ and $P\in\mathfrak{o}_{\mathfrak{p}}$, then we set
\[m_{\mathfrak{p}}=m_{\mathfrak{p}}(\mathcal{S},P):=\#\big\{\widetilde{F(P)}\,:\,F\in\mathcal{S}\big\}=\#\Orb_{\tilde{\mathcal{S}}}(\tilde{P}),\]
the number of points in the orbit of $P$ modulo $\mathfrak{p}$. Otherwise, we set $m_{\mathfrak{p}}(\mathcal{S},P)=\infty$, with the convention that $1/\infty=0$.
\end{defin}
Note that $m_{\mathfrak{p}}(\mathcal{S},P)\leq\N\mathfrak{p}$ for all but finitely many primes $\mathfrak{p}$ of $K$. Finally, to measure the size of sets of primes, we use the following notion of density.
\begin{defin}\label{def:log+density}
Let $\mathcal{P}$ be a set of primes of $K$. The \emph{upper logarithmic analytic density} of $\mathcal{P}$ is
\[\overline{\delta}(\mathcal{P}):=\limsup_{s\rightarrow1^+}\,(s-1)\sum_{\mathfrak{p}\in\mathcal{P}}\frac{\log\N\mathfrak{p}}{\N\mathfrak{p}^s}.\]
Likewise, the \emph{logarithmic analytic density} $\delta(\mathcal{P})$ is defined by the same expression with $\lim$ in place of $\limsup$, whenever this limit exists.
\end{defin}
Since the Dedekind zeta function of $K$ has a simple pole at $s=1$, the set of all primes of $K$ has density $1$. Moreover, every finite set of primes has density $0$, and $\overline{\delta}$ is subadditive. Lastly, we say that a function $L\colon[1,\infty)\to\mathbb{R}_{>0}$ is \emph{subpolynomial} if $\lim_{t\to\infty}L(t)/t^{\mu}=0$ for all $\mu>0$; for instance, $L(t)=(\log t)^{\kappa}$ is subpolynomial for every $\kappa>0$. We may now state our results on orbits modulo primes; compare to \cite[Theorem 7 and Corollary 9]{MR4662644}.
\begin{thm}\label{thm:orbits+mod+p} Let $K$ be a number field, let $r\geq2$, and let $\mathcal{S}=\langle f_1,\dots,f_r\rangle$ for some $f_i\in K[z]$ of degree at least $2$. Moreover, assume that
\vspace{.1cm}
\begin{enumerate}
    \item[\textup{(1)}] $\Gamma(\mathcal{S})\cap \mathfrak{o}_K^{\times}=\{1\}$,\vspace{.2cm}
    \item[\textup{(2)}] $\rank(\Gamma(\mathcal{S}))=r$.
    \vspace{.1cm}
\end{enumerate}
Then for every $\mathcal{S}$-escape point $P\in K$, there is a constant $C_1=C_1(K,\mathcal{S},P)$ such that
\[\sum_{\mathfrak{p}}\frac{\log\N\mathfrak{p}}{\N\mathfrak{p}\cdot m_{\mathfrak{p}}(\mathcal{S},P)^{\epsilon}}\leq \frac{C_1}{\epsilon}\qquad\text{for all $0<\epsilon<1$;}\]
here the sum is over all primes $\mathfrak{p}$ of $K$.
\end{thm}
\begin{proof}
As in the proof of Theorem \ref{thm:ht+count+poly}, conditions (1) and (2) imply that $\mathcal{S}$ is free of rank $r$ and that $P$ is a strongly $\mathcal{S}$-wandering point. Now view each $f_i$ as an endomorphism of $\mathbb{P}^1$ of degree $d_i=\deg(f_i)\geq2$, so that $f_i^*\mathcal{O}(1)\cong\mathcal{O}(d_i)$, and view $P$ as a point of $\mathbb{P}^1(K)$. Then $\mathcal{S}$ and $P$ satisfy the hypotheses of \cite[Theorem 7]{MR4662644}, and so there is a constant $C_1=C_1(K,\mathcal{S},P)$ such that the bound above holds with $m_{\mathfrak{p}}(\mathcal{S},P)$ replaced by the orbit size $m_{\mathfrak{p}}'$ of $P$ modulo $\mathfrak{p}$ in $\mathbb{P}^1$ used in \cite{MR4662644}. However, if $f_1,\dots,f_r$ have good reduction at $\mathfrak{p}$ and $P\in\mathfrak{o}_{\mathfrak{p}}$, then $m_{\mathfrak{p}}=m_{\mathfrak{p}}'$ by Remark \ref{rmk:good+reduction}, since the reduced polynomials preserve the affine line $\mathbb{A}^1(k_{\mathfrak{p}})\subseteq\mathbb{P}^1(k_{\mathfrak{p}})$. On the other hand, for all other primes $\mathfrak{p}$ we have $m_{\mathfrak{p}}=\infty$, and so the corresponding term in our sum is $0$. Therefore, our sum is bounded above by the sum in \cite[Theorem 7]{MR4662644}, and the claim follows.
\end{proof}
As a consequence, the orbit of an escape point modulo $\mathfrak{p}$ is large for most primes $\mathfrak{p}$.
\begin{cor}\label{cor:orbits+mod+p}
Let $K$, $\mathcal{S}$, and $P$ be as in Theorem \ref{thm:orbits+mod+p}. Then the following statements hold:
\vspace{.1cm}
\begin{enumerate}
    \item[\textup{(1)}] There is a constant $C_2=C_2(K,\mathcal{S},P)$ such that
    \[\overline{\delta}\Big(\big\{\mathfrak{p}\,:\,m_{\mathfrak{p}}(\mathcal{S},P)\leq\N\mathfrak{p}^{\gamma}\big\}\Big)\leq C_2\,\gamma\qquad\text{for all $0<\gamma<1$.}\]
    \item[\textup{(2)}] If $L$ is subpolynomial, then
    \[\delta\Big(\big\{\mathfrak{p}\,:\,m_{\mathfrak{p}}(\mathcal{S},P)\leq L(\N\mathfrak{p})\big\}\Big)=0.\]
\end{enumerate}
\end{cor}
\begin{proof}
For (1), let $0<\gamma<1$ and let $\mathcal{P}_\gamma=\{\mathfrak{p}\,:\,m_{\mathfrak{p}}(\mathcal{S},P)\leq\N\mathfrak{p}^{\gamma}\}$. Moreover, for $1<s<1+\gamma$ write $s=1+\gamma\epsilon$, so that $0<\epsilon<1$. Then $\N\mathfrak{p}^{s}=\N\mathfrak{p}\cdot(\N\mathfrak{p}^{\gamma})^{\epsilon}\geq\N\mathfrak{p}\cdot m_{\mathfrak{p}}(\mathcal{S},P)^{\epsilon}$ for all $\mathfrak{p}\in\mathcal{P}_\gamma$, and so Theorem \ref{thm:orbits+mod+p} implies that
\[(s-1)\sum_{\mathfrak{p}\in\mathcal{P}_\gamma}\frac{\log\N\mathfrak{p}}{\N\mathfrak{p}^s}\leq\gamma\epsilon\sum_{\mathfrak{p}}\frac{\log\N\mathfrak{p}}{\N\mathfrak{p}\cdot m_{\mathfrak{p}}(\mathcal{S},P)^{\epsilon}}\leq\gamma\epsilon\cdot\frac{C_1}{\epsilon}=C_1\gamma.\]
Letting $s\to1^+$, we deduce that $\overline{\delta}(\mathcal{P}_\gamma)\leq C_1\gamma$, and so (1) holds with $C_2=C_1$.

For (2), let $L$ be subpolynomial, let $\mathcal{P}_L=\{\mathfrak{p}\,:\,m_{\mathfrak{p}}(\mathcal{S},P)\leq L(\N\mathfrak{p})\}$, and fix $0<\mu<1$. Then $L(t)\leq t^{\mu}$ for all sufficiently large $t$, and so $\mathcal{P}_L$ is contained in the union of $\mathcal{P}_\mu$ and a finite set of primes. Hence (1) and the subadditivity of $\overline{\delta}$ imply that $\overline{\delta}(\mathcal{P}_L)\leq C_2\mu$. Since $\mu$ was arbitrary, $\overline{\delta}(\mathcal{P}_L)=0$, and so $\delta(\mathcal{P}_L)$ exists and equals $0$.
\end{proof}
\begin{rmk}\label{rmk:log+kappa} Taking $L(t)=(\log t)^{\kappa}$ in part (2) of Corollary \ref{cor:orbits+mod+p}, we see that for every $\kappa>0$, the orbit of an escape point $P$ modulo $\mathfrak{p}$ has more than $(\log\N\mathfrak{p})^{\kappa}$ points for a set of primes $\mathfrak{p}$ of logarithmic analytic density one, since the set of all primes of $K$ has density one. In particular, this establishes statement (3) of Theorem \ref{thm:intro+orbits}. Moreover, as in Remark \ref{rmk:separated+ht}, the hypotheses of Theorem \ref{thm:orbits+mod+p} hold whenever the leading coefficients of the generators of $\mathcal{S}$ can be separated by valuations, in the sense of Corollary \ref{cor:prime+separation}.
\end{rmk}
We now prove Theorem \ref{thm:intro+orbits} from the introduction.
\begin{proof}[(Proof of Theorem \ref{thm:intro+orbits})]
Let $c_i=\lc(f_i)$, so that $\Gamma(\mathcal{S})$ is generated by $c_1,\dots,c_r$. We first check that the hypothesis of Theorem \ref{thm:intro+orbits} is equivalent to conditions (1) and (2) of Theorems \ref{thm:ht+count+poly} and \ref{thm:orbits+mod+p}. If $c_1,\dots,c_r$ are multiplicatively independent modulo units, then $\Gamma(\mathcal{S})\cap\mathfrak{o}_K^\times=\{1\}$, since every element of $\Gamma(\mathcal{S})$ is of the form $c_1^{t_1}\cdots c_r^{t_r}$. Moreover, $c_1,\dots,c_r$ are multiplicatively independent, since $1\in\mathfrak{o}_K^\times$, and so $\rank\Gamma(\mathcal{S})=r$. Conversely, if both conditions hold and $c_1^{t_1}\cdots c_r^{t_r}\in\mathfrak{o}_K^\times$, then $c_1^{t_1}\cdots c_r^{t_r}=1$ by the first condition, and so $t_1=\dots=t_r=0$ by the second, since $\Gamma(\mathcal{S})$ is generated by the $r$ elements $c_1,\dots,c_r$.

Now, since $c_1,\dots,c_r$ are multiplicatively independent, they are also multiplicatively independent relative to $d_1,\dots,d_r$. Hence, Theorem \ref{thm:lt+free} implies that $\mathcal{S}$ is free of rank $r$ and that the leading term map $\mathcal{S}\to\lt(\mathcal{S})$ is injective. Therefore, statement (1) follows from Theorem \ref{thm:strongly-wandering}, statement (2) follows from Theorem \ref{thm:ht+count+poly}, and statement (3) follows from Corollary \ref{cor:orbits+mod+p} and Remark \ref{rmk:log+kappa}. Finally, there are infinitely many $\mathcal{S}$-escape points in $K$ by Remark \ref{rmk:many+escape}.
\end{proof}
\begin{rmk}\label{rmk:further+directions}
There remains plenty to study in this area. In particular, it would be interesting to obtain explicit presentations and structural results for semigroups of monomials whose leading coefficients include roots of unity, where the group $\Gamma(\mathcal{M})$ has torsion and the action of Section \ref{sec:monomials} loses information. Likewise, it would be interesting to extend the methods of this paper to semigroups of higher-dimensional polynomial maps. 
\end{rmk}

\bibliographystyle{plain}
\bibliography{main}
\bigskip 
\bigskip 
\end{document}